\documentclass[11pt]{amsart}
\usepackage{amsmath,amsfonts,graphicx}
\usepackage{amssymb}
\usepackage{comment}
\usepackage{color}
\usepackage{tikz}
\usetikzlibrary{arrows.meta,calc,decorations.markings,decorations.pathreplacing,intersections,patterns}

\usepackage{float}
\usepackage[caption = false]{subfig}
\newtheorem{thm}{Theorem}[section]
\newtheorem{prp}[thm]{Proposition}
\newtheorem{lmm}[thm]{Lemma}
\newtheorem{cor}[thm]{Corollary}
\newtheorem{dfn}[thm]{Definition}
\newtheorem{rmk}[thm]{Remark}

\newtheorem{exm}[thm]{Example}

\renewcommand{\theenumi}{\arabic{enumi}}
\renewcommand{\labelenumi}{(\theenumi)}

\begin{document}

\title[Monodromy for the cubic family]{Saddle parameters, kneading sequences, and monodromy for the cubic family}
\author{Yutaka Ishii and Thomas Richards}
\date{\today}

\begin{abstract}
%We investigate the monodromy action for cubic maps, developing an analogue of our earlier paper concerning pseudo-monodromy. We describe the monodromy induced by traversing certain loops using the kneading sequence of saddle points of the shift locus. 
We investigate the monodromy action problem of the Cantor Julia sets for the cubic family. The main purpose of this paper is to relate the monodromy action of the fundamental group of the shift locus to the celebrated dynamical invariant, the kneading sequences of a cubic map. This is done by analyzing the angles of the external rays landing on a saddle of the Green function in the parameter space. The result can be regarded as a continuation of our previous work, and also as a step towards a similar monodromy problem for the complex H\'enon family.
\end{abstract}

\maketitle

\section{Introduction}\label{sec:intro}

In this article, we consider the monodromy action problem of the Cantor Julia sets for the cubic family given by
\[
f_{a,b}(z)=z^3-3a^2z+b,\qquad (a,b)\in\mathbb{C}^2
\]
in terms of certain symbolic dynamics. The monodromy action problem in complex dynamics was first discussed in the seminal paper~\cite{BDK}. There, the authors considered the action of the fundamental group of the shift locus $\pi_1(\mathcal{S}_d)$ for polynomials of degree $d\ge 3$ on the full-shift $\sigma : \{0, 1,\dots, d-1\}^{\mathbb{N}}\circlearrowleft$, and showed that the corresponding homomorphism to its automorphism group $\mathrm{Aut}(\{0, 1,\dots, d-1\}^{\mathbb{N}}, \sigma)$ is surjective.

\begin{figure}[t]
\centering
\includegraphics[width=0.9\textwidth]{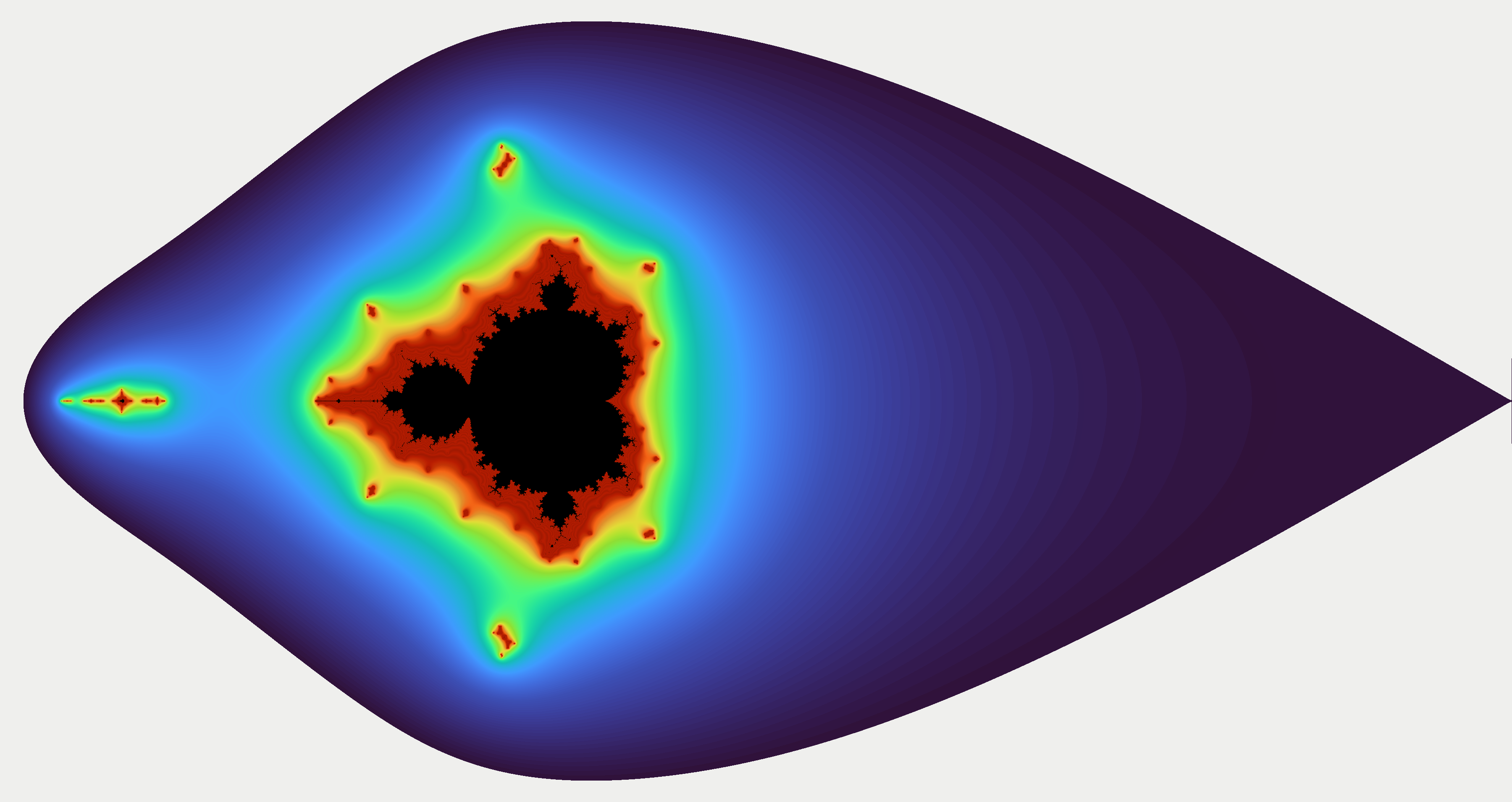}
\caption{Branner-Hubbard slice $BH_\zeta$ for $\zeta>1$.}\label{fig:BH}
\end{figure}

The purpose of this paper is to relate this monodromy action to the kneading sequence of a cubic map. This will be done by analysing the angles of the parameter rays landing at a saddle point of the Green function in a parameter space slice. This work can be regarded as a continuation of our previous article for the quadratic family~\cite{IR1}, and also as a step towards a similar monodromy problem for the complex H\'enon family in  $\mathbb{C}^2$, known as Lipa's monodromy action conjecture~\cite{Li} (see the end of this section).

Let us recall some basic terminology for cubic dynamics. We are interested in the shift locus $\mathcal{S}_3$, the set of parameters in $\mathbb{C}^2$ for which the orbits of both critical points $z=\pm a$ tend to infinity. For these parameters the map $f=f_{a,b}$ on its Julia set is topologically conjugate to the shift map on $\{0,1,2\}^{\mathbb{N}}$. Assume that the rates of escape to infinity of the two critical points are distinct. We call the critical point that escapes faster (resp. slower) the \emph{faster-escaping} (resp. \emph{slower-escaping})  \emph{critical point} and denote it by $c_1$ (resp. $c_2$), and we call its image under $f$ the \emph{faster-escaping} (resp. \emph{slower-escaping}) \emph{critical value} and denote it by $v_1$ (resp.\ $v_2$)~\cite{BH1}.

Since the parameter space of the cubic family $\mathbb{C}^2$ is complex two-dimensional, it is convenient to work in a meaningful complex one-dimensional slice. Let $\Delta=\{|z|<1\}$ be the open unit disc and let $\varphi_{a,b}$ be the B\"ottcher coordinate for $f_{a,b}$ defined near $\infty$. The \emph{Branner-Hubbard slice} at $\zeta\in\mathbb{C}\setminus\overline{\Delta}$ is the complex one-dimensional submanifold of the parameter space given by
\[
\mathrm{BH}_\zeta\equiv\bigl\{(a,b)\in\mathbb{C}^2:\ G_{a,b}(a)>G_{a,b}(-a),\ \lim_{z\to-2a}\varphi_{a,b}(z)=\zeta\bigr\}
\]
(see Figure~\ref{fig:BH}). Here $-2a$ is the co-critical point of the faster-escaping critical point $c_1=a$, so that $\varphi_{a,b}(v_1)=\zeta^3$. More details can be found in Section~\ref{subsec:cubic}.

For each $\lambda\in\mathrm{BH}_\zeta$, the \emph{dynamical Green function} $G_\lambda$ of the  cubic map $f_\lambda$ is a continuous subharmonic function on $\mathbb{C}$. The map $H : \lambda \to G_\lambda(c_2)$ is called the \emph{parameter Green function} on $\mathrm{BH}_\zeta$. It is continuous and subharmonic, and $H(\lambda)>0$ if and only if $\lambda\in\mathcal{S}_3\cap \mathrm{BH}_\zeta$.

Now fix $\zeta>1$. A gradient curve of $H$ is called a \emph{parameter ray}, and the parameter rays are parametrised by their angle in $\mathbb{T}=\mathbb{R}/\mathbb{Z}$. Every saddle point $s$ of $H$ is the landing point of exactly two parameter rays (Proposition~7.1 in~\cite{BH2}) with angles $\theta^-_s<\theta^+_s$, and we put $\Pi_1(s)\equiv[\theta^-_s,\theta^+_s]$. A \emph{fundamental loop} $\gamma_s$ consists of these two rays and an arc of a large equipotential, and a \emph{basic loop} is a simple loop in a critical level set of $H$. Its root, if it has one, is a saddle on it whose fundamental loop surrounds it (see Section~\ref{subsec:cubic}). When the slower-escaping critical value lies on the dynamical ray of angle $\alpha$, the rays through the two critical points cut the circle into three sets $\mathbb{T}_0$, $\mathbb{T}_1(\alpha)$ and $\mathbb{T}_2(\alpha)$ (see Section~\ref{subsec:monodromy}), so every angle has an itinerary over $\{0,1,2\}$. The itinerary of $\theta^-_s$ for the partition at $\alpha=\theta^-_s$, read just inside $\Pi_1(s)$ and cut at the depth of $s$, is the \emph{kneading sequence} $K(s)$ of the saddle $s$ (Definition~\ref{def:kneading}).

The core of this paper is Theorem \ref{thm:codes}. From this, we deduce the following principal results.

\begin{itemize}
\item \emph{Main theorem (Theorem~\ref{thm:main}).} We use a coding by four letters $\{0, 1, 2, \star\}$ with $\star$ for the piece where the partitions at $\theta^-_s$ and $\theta^+_s$ differ. In this coding, an angle lies in $\Pi_1(s)$ if and only if its itinerary begins with the kneading sequence of a saddle \emph{conspicuous to} $s$ (Definition~\ref{def:conspicuous}) modified as follows: the letter at each \emph{return time} (Definition~\ref{def:return}) may be replaced by $1$, $2$ or $\star$, and the word is cut after its first $\star$. This is the analogue of Theorem~4.1 in~\cite{IR1}.
\item \emph{Fundamental loops (Corollary~\ref{cor:monodromy}).} The monodromy along $\gamma_s$ exchanges $1$ and $2$ exactly at the entries where the four-letter itinerary has the letter $\star$, that is, at the nonzero entries after which the orbit of the angle enters $\Pi_1(s)$. Together with Theorem~\ref{thm:main}, this describes the monodromy along $\gamma_s$ by the kneading sequences of the saddles conspicuous to $s$ and their return times. This is the analogue of Corollary~4.2 in~\cite{IR1}.
\item \emph{Basic loops (Theorem~\ref{thm:basic}).} The marker set of the basic loop rooted at $s$ consists of the words obtained from $K(s)$ by replacing the letter at each return time of $s$ by $1$ or by $2$ (for a basic loop without root, the marker set becomes more complicated; see Theorem~\ref{thm:basic} for more detail).
%the kneading sequence $K(q)$ of the saddle $q$ with the smallest wake containing the loop is first extended by letters $2$, and a basic loop in $\{H=h_n\}$ lying in no wake of a saddle of depth $\le n$ has the marker set $\{1,2\}^n$. 
This can be compared with Figure~4.1 of~\cite{D}, obtained from the theory of pictographs~\cite{DP}.
\end{itemize}

\noindent 
Compared with the quadratic case~\cite{IR1}, there are three main differences. First, each conspicuous saddle has its own return times, given by periodic angles inside its lobe rather than by the orbit of its leaf. In~\cite[Definition 5.2]{IR1} the return times are the periods of the conspicuous components, each contributing only its last letter. Second, 
%at a return time the letter may be $1$, $2$ or $\star$, not only $\star$. Third, 
our description in Theorem~\ref{thm:main} is an equality, because the orbit of the leaf of a saddle never returns to its wake (see Lemma~\ref{lem:minor} and compare~\cite[Remark 4.3]{IR1}), and it concerns the true monodromy rather than a pseudo-monodromy. Finally, there is no analogue of Lavaurs' lemma~\cite[Lemma~3.3]{IR1} in the cubic case, which was essential in the proof of quadratic case. For instance, $\{11/27, 16/27\}$ is conspicuous to $\{10/27, 17/27\}$, and both have depth~$3$.

This article is strongly motivated by a similar monodromy problem for the complex H\'enon family in $\mathbb{C}^2$, known as Lipa's monodromy action conjecture~\cite{Li} (see also~\cite{R, IR1}). As a step towards this conjecture, we have shown a degenerate version of the conjecture for the quadratic family in terms of pseudo-monodromy~\cite{IR1} (see also~\cite{A1, A2, BB}). The first motivation of the current paper is to generalise this result to higher degree, where we can discuss the true monodromy rather than a pseudo-monodromy.

The second motivation comes from the numerical observation that there is a close relationship between the parameter spaces of the H\'enon family and of the cubic family (see, e.g., Milnor's paper~\cite{M}). Indeed, some H\'enon maps behave as if they were polynomial maps with two critical points. Moreover, in our ad hoc discussion of the monodromy action conjecture for the H\'enon family~\cite{IR2} it is essential to analyse maps with ``critical relations'', which, in the cubic family, are exactly the maps at the saddle parameters of this paper (see Proposition~\ref{prop:critrel}). Therefore, this paper can be regarded as a second step towards Lipa's monodromy action conjecture for the complex H\'enon family.

\section{Preliminaries}\label{sec:prelim}

\subsection{The cubic family}\label{subsec:cubic}
In this section we gather some preliminaries on the dynamics of the cubic family which will be necessary in the rest of this article. See Section~8.2 of~\cite{BH2} as well as~\cite{B, D} for more details.

Let $f(z)=f_{a,b}(z)=z^3-3a^2z+b$ be the cubic family where $(a,b)\in\mathbb{C}^2$. Each cubic map $f_{a,b}$ has two critical points $z=\pm a$ counted with multiplicity. The \emph{shift locus} for the cubic family is given as
\[
\mathcal{S}_3\equiv\bigl\{(a,b)\in\mathbb{C}^2:\ |f^{n}_{a,b}(\pm a)|\to\infty, \ n\to\infty\bigr\}.
\]
Note that if $(a,b)\in\mathcal{S}_3$, then the Julia set $J_{a,b}$ of $f_{a,b}$ is a Cantor set and the restriction $f_{a,b}:J_{a,b}\to J_{a,b}$ is topologically conjugate to the shift map $\sigma:\{0,1,2\}^{\mathbb{N}}\to\{0,1,2\}^{\mathbb{N}}$ on the space of one-sided symbol sequences over the alphabet $\{0,1,2\}$.

\begin{figure}[t]
\centering
\includegraphics[width=0.55\textwidth]{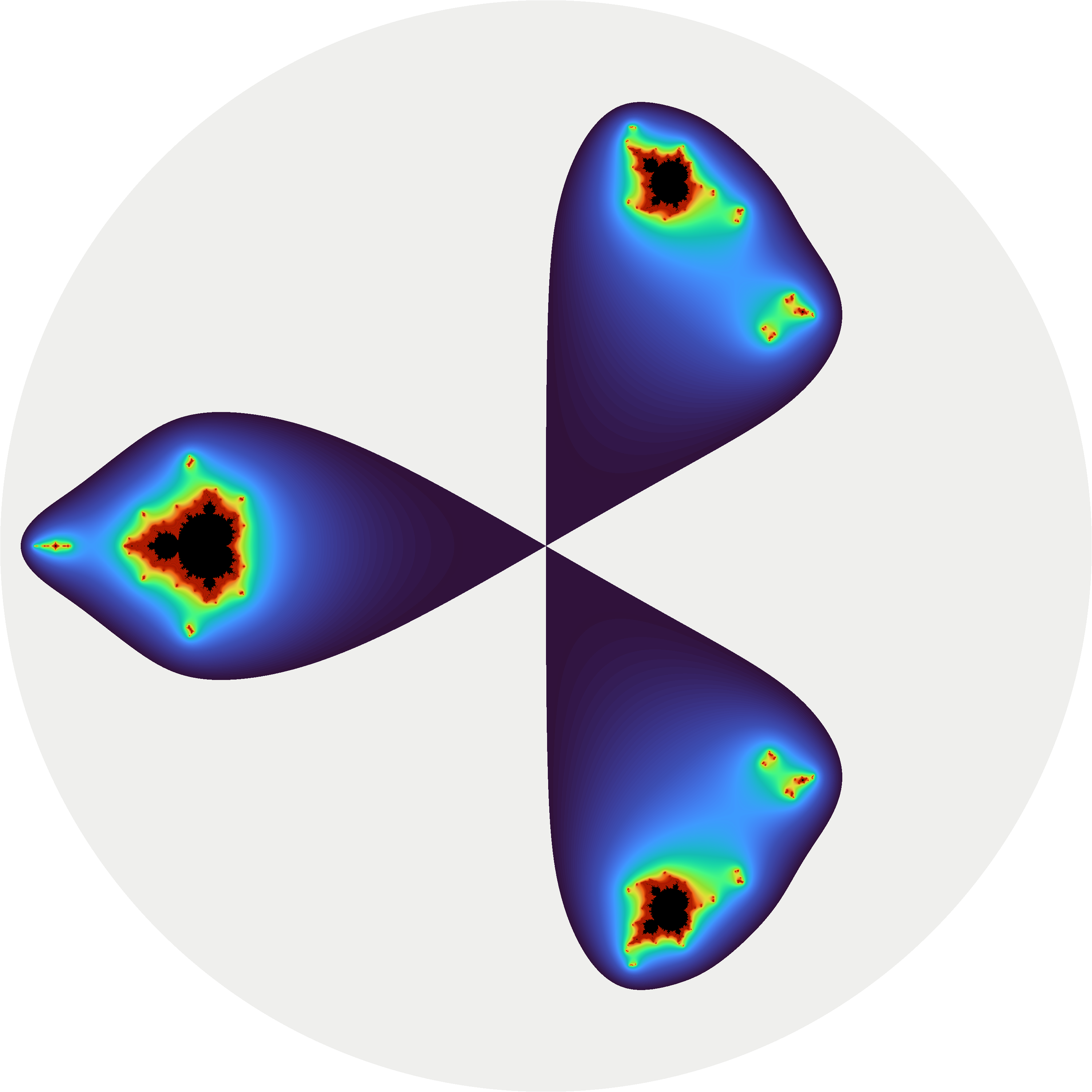}
\caption{Fibre of $\psi^+$ over $\zeta>1$.}\label{fig:fiber}
\end{figure}

To compare the rates of escape of the two critical points of $f_{a,b}$, we introduce the \emph{dynamical Green function} of $f=f_{a,b}$ as
\[
G_f(z)=G_{a,b}(z)\equiv\lim_{n\to\infty}\frac{1}{3^n}\log^+|f^{n}_{a,b}(z)|,
\]
where $\log^+x=\log\max\{1,x\}$ for $x\in[0,\infty)$. Let us define
\[
\mathcal{T}^{\pm}\equiv\bigl\{(a,b)\in\mathbb{C}^2:\ G_{a,b}(\pm a)\ge G_{a,b}(\mp a)\ge 0\bigr\}.
\]
For $(a,b)\in\mathcal{T}^+$, we call $c_1=a$ the \emph{faster-escaping critical point} of $f_{a,b}$ and $v_1=f_{a,b}(c_1)$ the \emph{faster-escaping critical value} of $f_{a,b}$. We also call $c_2=-a$ the \emph{slower-escaping critical point} of $f_{a,b}$ and $v_2=f_{a,b}(c_2)$ the \emph{slower-escaping critical value} of $f_{a,b}$.

Let
\[
\varphi_{a,b}(z)\equiv\lim_{n\to\infty}\bigl(f^{n}_{a,b}(z)\bigr)^{\frac{1}{3^n}}
\]
be the B\"ottcher coordinate of $f_{a,b}$ defined near $\infty$, where we take an appropriate branch of the $3^n$-th root in the formula so that $\varphi_{a,b}$ is tangent to the identity at $\infty$. This defines an analytic function in a neighbourhood of $v_1$. Note that we have $G_{a,b}(z)=\log|\varphi_{a,b}(z)|$. By Proposition~11.3 and Corollary~13.3 in~\cite{BH1} (see also page~294 of~\cite{BH2}), the map
\[
\psi^+:\mathcal{T}^+\longrightarrow\mathbb{C}\setminus\overline{\Delta}
\]
given by $\psi^+(a,b)\equiv\varphi_{a,b}(v_1)$, where $\Delta=\{z\in\mathbb{C}:|z|<1\}$, is a fibre bundle over $\mathbb{C}\setminus\overline{\Delta}$ with fibres homeomorphic to a trefoil clover leaf, i.e.\ three closed topological discs identified at one point of their boundaries (see Figure~\ref{fig:fiber}). Moreover,
\[
\tilde\psi^+:\mathcal{T}^+\setminus\partial\mathcal{T}^+\longrightarrow\mathbb{C}\setminus\overline{\Delta}
\]
given by $\tilde\psi^+(a,b)\equiv\lim_{z\to-2a}\varphi_{a,b}(z)$ is a non-trivial fibre bundle with fibres homeomorphic to an open disc. Note that $-2a$ is the co-critical point of $c_1$, i.e.\ the preimage of $v_1=-2a^3+b$ under $f_{a,b}$ other than $c_1$.

The \emph{Branner-Hubbard slice} at $\zeta\in\mathbb{C}\setminus\overline{\Delta}$ is given by
\[
\mathrm{BH}_\zeta\equiv(\tilde\psi^+)^{-1}(\zeta).
\]
We see that
\[
(\psi^+)^{-1}(\zeta^3)=\bigl(\mathrm{BH}_\zeta\sqcup\mathrm{BH}_{\omega\zeta}\sqcup\mathrm{BH}_{\omega^2\zeta}\bigr)\big/{\sim}
\]
where $\omega\in\mathbb{C}$ is a primitive cube root of unity and $\sim$ denotes the identification of the three BH-slices at $a=0$.

In this article we are interested in the relation between the combinatorial structure of the Branner-Hubbard slice and the monodromy along loops in the slice. Below we assume that $\zeta$ is real and $\zeta>1$, and concentrate on $\mathrm{BH}_\zeta$.

Define the \emph{parameter Green function} of the cubic family as the restriction of
\[
H(a,b)\equiv G_{a,b}(c_2)
\]
to the slice $\mathrm{BH}_\zeta$. This is a non-negative continuous subharmonic function on $\mathrm{BH}_\zeta$, and strictly positive if and only if $(a,b)\in\mathrm{BH}_\zeta\cap\mathcal{S}_3$. Let $S$ be the set of saddles of $H$ on $\mathrm{BH}_\zeta\cap\mathcal{S}_3$.

In the dynamical plane, $\varphi_{a,b}$ is defined in a neighbourhood of $\infty$. External rays are defined, and are naturally parametrised by $\mathbb{T}$. When $(a,b)\in\mathrm{BH}_\zeta\cap\mathcal{S}_3$, every external ray near $\infty$ extends as a gradient curve of $G_{a,b}$ either until it hits a saddle point of $G_{a,b}$ or approaches the Julia set. In particular, at most one external ray passes through the slower-escaping critical value $v_2$.

\begin{figure}[t]
\centering
\includegraphics[width=0.72\textwidth]{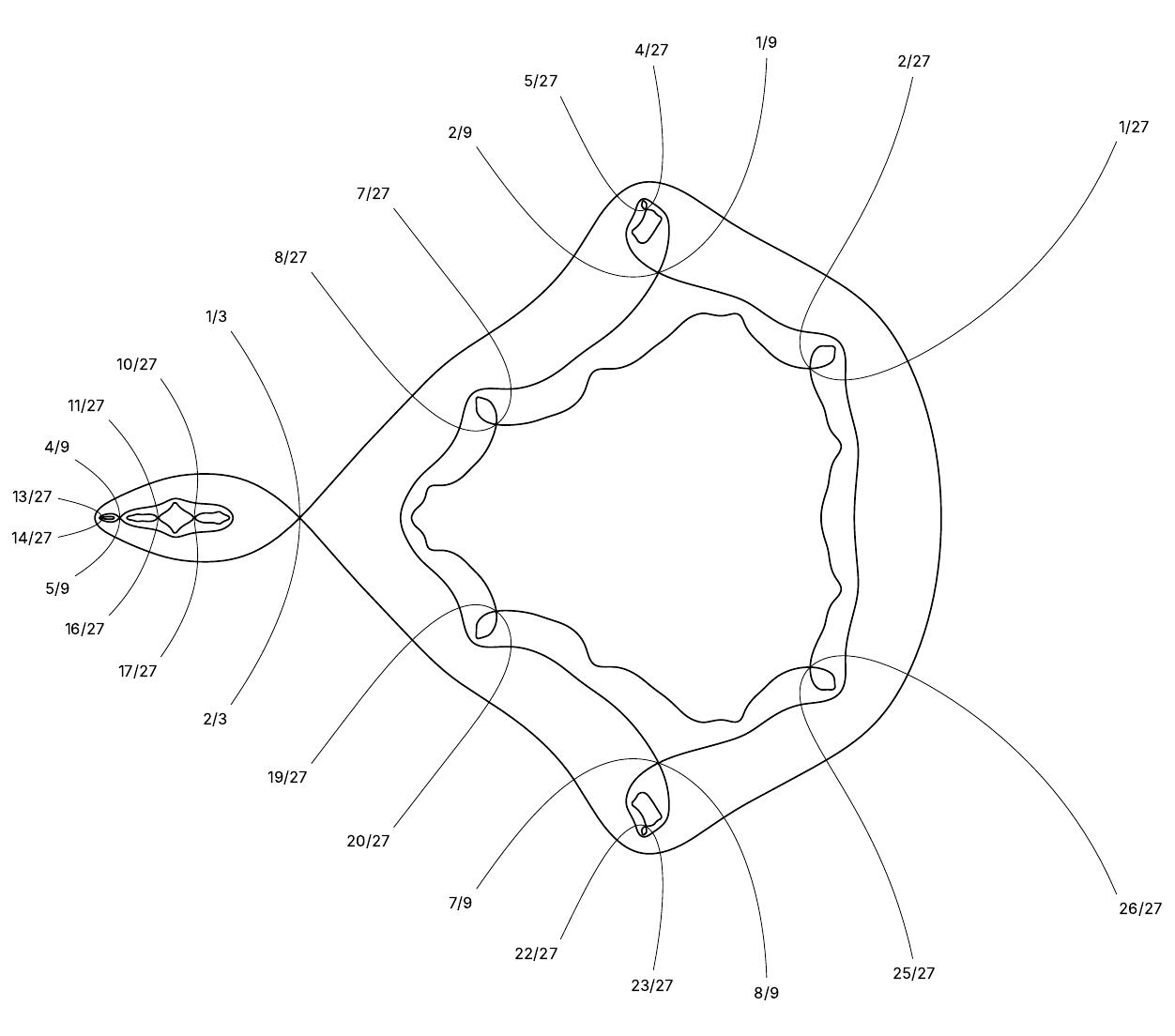}
\caption{Equipotential curves and parameter rays in $\mathrm{BH}_\zeta$ ($\zeta>1$).}\label{fig:rays}
\end{figure}

In the parameter space, the \emph{parameter ray} of angle $\theta\in\mathbb{T}$ is the set of parameters in $\mathrm{BH}_\zeta\cap\mathcal{S}_3$ at which $v_2$ lies on the dynamical ray of angle $\theta$ (see Figure~\ref{fig:rays}). When a parameter ray hits a saddle point $s\in S$, we call its angle a \emph{landing angle} of $s$.

By Proposition~7.1 in~\cite{BH2}, every saddle $s$ is the landing point of exactly two parameter rays, whose angles have the form $p/3^k$. The assumption that $\zeta$ is real and $\zeta>1$ is essential for our normalisation of the angles: since $\varphi_{a,b}(v_1)=\zeta^3>0$, the critical value $v_1$ lies on the dynamical ray of angle $0$, so that the rays crashing at $c_1$ are those of angles $1/3$ and $2/3$ (Section~\ref{subsec:itineraries}). This is used throughout, for instance in the proof of Lemma~\ref{lem:minor}.

The saddles of the parameter Green function have the following dynamical description.

\begin{dfn}\label{def:critrel}
We say that $f_{a,b}$ satisfies a \emph{critical relation} if there exists $N\ge 1$ such that $f^{N}_{a,b}(c_2)=c_1$.
\end{dfn}

Saddles of $H$ are characterised by this critical relation. The following result is stated without proof at the top of page~45 of~\cite{B}. For the reader's convenience we give a proof below. 

\begin{prp}\label{prop:critrel}
Let $(a,b)\in\mathrm{BH}_\zeta$. Then, $f_{a,b}$ satisfies a critical relation if and only if $(a,b)$ is a saddle parameter.
\end{prp}

\begin{proof}
Let $(a,b)\in\mathrm{BH}_\zeta$. Note first that $a\ne0$, since $\mathrm{BH}_\zeta$ lies in $\mathcal{T}^+\setminus\partial\mathcal{T}^+$. If $c_2$ does not escape, then $f_{a,b}$ satisfies no critical relation, since $f^{N}(c_2)=c_1$ would force $c_2$ to escape together with $c_1$. On the other hand, $(a,b)$ is not a saddle parameter, since $S\subseteq\mathrm{BH}_\zeta\cap\mathcal{S}_3$ by definition.

So we may assume that $(a,b)\in\mathrm{BH}_\zeta\cap\mathcal{S}_3$. As explained in Section~\ref{subsec:parameter}, which rests on \cite[Theorem~3.1, Theorem~8.2]{BH2}, the map $\lambda\mapsto\Phi_\lambda(v_2)$ is conformal on the chart of a pattern, and $H=\frac13h_{\mathcal{P}(\lambda)}(\Phi_\lambda(v_2))$ there. Moreover, $\Phi_\lambda$ is an isomorphism with $h_{\mathcal{P}(\lambda)}\circ\Phi_\lambda=G$ above the level $H(\lambda)$, and $v_2$ lies above this level. Hence $(a,b)$ is a critical point of $H$ if and only if $v_2$ is a critical point of $G$. Now the critical points of $G$ in $\{G>0\}$ are the iterated preimages of $c_1$ and of $c_2$, which lie at the levels $G_1/3^k$ and $H/3^k$, $k\ge0$. Since $G(v_2)=3H>H$, the point $v_2$ is not a preimage of $c_2$. Therefore $v_2$ is a critical point of $G$ if and only if $f^{m}(v_2)=c_1$ for some $m\ge0$, that is, if and only if $f^{N}(c_2)=c_1$ with $N=m+1\ge1$. Finally, every critical point of the harmonic function $H$ on $\mathrm{BH}_\zeta\cap\mathcal{S}_3$ is a saddle, since in a local coordinate $H$ is the real part of a holomorphic function, which has no local extremum. Hence $f_{a,b}$ satisfies a critical relation if and only if $(a,b)$ is a saddle parameter. 
\end{proof}

%The essential input is the conformality of the chart $\lambda\mapsto\Phi_\lambda(v_2)$ \cite[Theorem~8.2]{BH2}: without it, a critical point of $H$ need not correspond to a critical point of $G$ at $v_2$.

We will consider two main classes of loops in the Branner-Hubbard slice. For $s\in S$, we write $\Theta(s)=\{\theta^-_s,\theta^+_s\}$, with $\theta^-_s<\theta^+_s$, for its two landing angles, and $\Pi_1(s)\equiv[\theta^-_s,\theta^+_s]\subset\mathbb{T}$.

\begin{dfn}\label{def:fundloop}
A loop $\gamma_s$ in $\mathrm{BH}_\zeta$ is called a \emph{fundamental loop} if it consists of two parameter rays landing at the same saddle point $s$ together with the part of an equipotential curve of $H$ corresponding to the interval $\Pi_1(s)$. The saddle $s$ is called the \emph{root} of $\gamma_s$.
\end{dfn}

By Proposition~11.1 in~\cite{BH2}, the fundamental group of the shift locus in a BH-slice is generated by the fundamental loops $\{\gamma_s\}_{s\in S}$. In addition to fundamental loops we will also consider loops contained in critical level sets of $H$.

\begin{dfn}\label{def:basicloop}
A loop $\beta$ in $\mathrm{BH}_\zeta$ is called a \emph{basic loop} if it is simple and is contained in a level set of $H$ at a value of the form $(\log\zeta)/3^n$. The \emph{root} of a basic loop $\beta$ is a saddle point $s\in\beta$ such that the fundamental loop $\gamma_s$ surrounds $\beta$.
\end{dfn}

Note that a basic loop need not have a root. Basic loops carry the simplest monodromy, an explicit marker automorphism (Theorem~\ref{thm:basic}).

\begin{rmk}\label{rem:pi1}
The group $\pi_1(\mathcal{S}_3)$ can be recovered from $\pi_1(\mathrm{BH}_\zeta\cap\mathcal{S}_3)$ as follows. Putting $\mathcal{E}^{\pm}=\mathcal{T}^{\pm}\cap\mathcal{S}_3$, we have $\mathcal{S}_3=\mathcal{E}^+\cup\mathcal{E}^-$. It was shown in Corollary~11.4 of~\cite{BH2} that $\pi_1(\mathcal{E}^+)$ is isomorphic to the semi-direct product $\pi_1(\mathrm{BH}_\zeta\cap\mathcal{S}_3)\rtimes_\mu\pi_1(\mathbb{C}\setminus\overline{\Delta})$ with respect to $\mu:\pi_1(\mathrm{BH}_\zeta\cap\mathcal{S}_3)\to\pi_1(\mathrm{BH}_\zeta\cap\mathcal{S}_3)$ induced by the monodromy along $\mathbb{C}\setminus\overline{\Delta}$. Then, by van Kampen's theorem, we see that $\pi_1(\mathcal{S}_3)$ is isomorphic to the amalgamated product of $\pi_1(\mathcal{E}^+)$ and $\pi_1(\mathcal{E}^-)$ along $\pi_1(\mathcal{E}^+\cap\mathcal{E}^-)$. See Chapter~11 of~\cite{BH2} for more details.
\end{rmk}

\begin{figure}[t]
\centering
\includegraphics[width=0.8\textwidth]{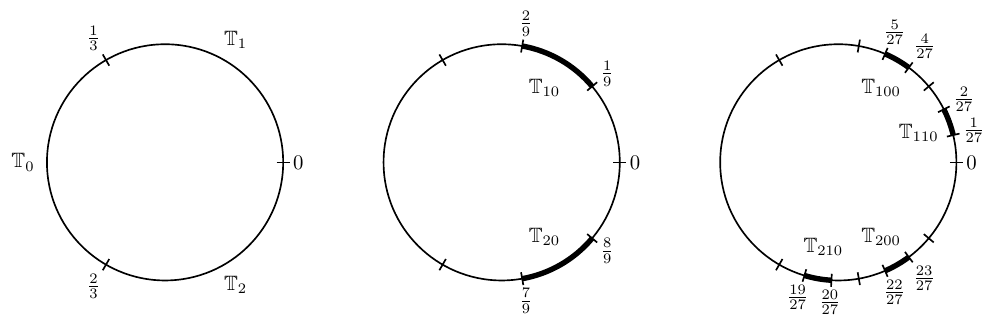}
\caption{The $\{0,1,2\}$-partition of the circle.}\label{fig:partition}
\end{figure}

\subsection{Monodromy action}\label{subsec:monodromy}
Let $\pi_1(\mathcal{S}_3,*)$ be the fundamental group of the shift locus $\mathcal{S}_3$. Take a loop $\gamma\in\pi_1(\mathcal{S}_3,*)$ with $\gamma(0)=\gamma(1)=*$. By hyperbolicity, a conjugacy $\delta_0:J_{\gamma(0)}\to\{0,1,2\}^{\mathbb{N}}$ extends continuously to conjugacies $\delta_t:J_{\gamma(t)}\to\{0,1,2\}^{\mathbb{N}}$ for $t\in[0,1]$, where $J_{\gamma(t)}$ is the Julia set of $f_{\gamma(t)}$. Since $J_{\gamma(0)}=J_{\gamma(1)}$, one can see that the composition $\delta_0\circ(\delta_1)^{-1}$ is an automorphism of $\{0,1,2\}^{\mathbb{N}}$ which commutes with the shift map. This defines the monodromy map
\[
\rho:\pi_1(\mathcal{S}_3,*)\longrightarrow\mathrm{Aut}(\{0,1,2\}^{\mathbb{N}},\sigma),
\]
where $\mathrm{Aut}(\{0,1,2\}^{\mathbb{N}},\sigma)$ is the group of shift-commuting automorphisms of $\{0,1,2\}^{\mathbb{N}}$. Thus $\rho(\gamma)$ sends the code of a point $z\in J_{\gamma(0)}$ to the code of the point reached by following $z$ once around $\gamma$. 

Following~\cite{As, BDK}, a finite set $M$ of finite words over $\{0,1,2\}$ defines a map $\mu_M$ of $\{0,1,2\}^{\mathbb{N}}$ commuting with the shift: $\mu_M(\varepsilon)$ is obtained from $\varepsilon=\varepsilon_0\varepsilon_1\cdots$ by exchanging $1$ and $2$ at every entry $\varepsilon_m\in\{1,2\}$, $m\ge 0$, such that $\varepsilon_{m+1}\varepsilon_{m+2}\cdots$ begins with a word of $M$, simultaneously for all such $m$. Marker maps describe automorphisms of the shift by finitely many words, which makes them the natural target for a monodromy formula.

\begin{dfn}\label{def:marker}
Let $\gamma\in\pi_1(\mathcal{S}_3,*)$ be a loop in $\mathcal{S}_3$. A finite set $M$ of finite words over $\{0,1,2\}$ is called a \emph{marker set} for $\gamma$ if $\rho(\gamma)=\mu_M$. An element of a marker set is called a \emph{marker}.
\end{dfn}

Let $\sigma:\mathbb{T}\to\mathbb{T}$ be the angle-tripling map. For $\alpha\in\mathbb{T}$ set $\mathbb{T}_0=[1/3,2/3]$, $\mathbb{T}_1(\alpha)=[\alpha/3,1/3]\cup[2/3,\alpha/3+2/3]$ and $\mathbb{T}_2(\alpha)=[\alpha/3+2/3,\alpha/3+1]$, an arc through $0$. For a saddle $s$ we use the partition with $\alpha=\theta^-_s$, and write $\mathbb{T}_{\star_1}=\mathbb{T}_1(\theta^-_s)\cap\sigma^{-1}(\Pi_1(s))=[\theta^-_s/3,\theta^+_s/3]$, $\mathbb{T}_{\star_2}=\mathbb{T}_2(\theta^-_s)\cap\sigma^{-1}(\Pi_1(s))=[\theta^-_s/3+2/3,\theta^+_s/3+2/3]$, up to one point each, and $\mathbb{T}_\star=\mathbb{T}_{\star_1}\cup\mathbb{T}_{\star_2}$. Note that $\sigma^{-1}(\Pi_1(s))$ consists of three connected components, and for the alphabet $\{0,1,2\}$ there are three possible types of exchanges of letters $0\leftrightarrow1$, $0\leftrightarrow2$ and $1\leftrightarrow2$. However, in Lemma~\ref{lem:switch}, we will see that only the exchange $1\leftrightarrow2$ can occur.

When we change the parameter along the fundamental loop $\gamma_s$, the angle of the external ray passing through the slower-escaping critical value varies from $\theta^-_s$ to $\theta^+_s$. Then, the angle of the external ray crashing at the slower-escaping critical point varies from $\theta^-_s/3$ to $\theta^+_s/3$ and the angle of the other external ray crashing at the slower-escaping critical point varies from $(\theta^-_s+2)/3$ to $(\theta^+_s+2)/3$. Hence the two landing sets corresponding to $\mathbb{T}_{\star_1}$ and $\mathbb{T}_{\star_2}$ are exchanged.

\begin{figure}
\includegraphics[scale=0.75]{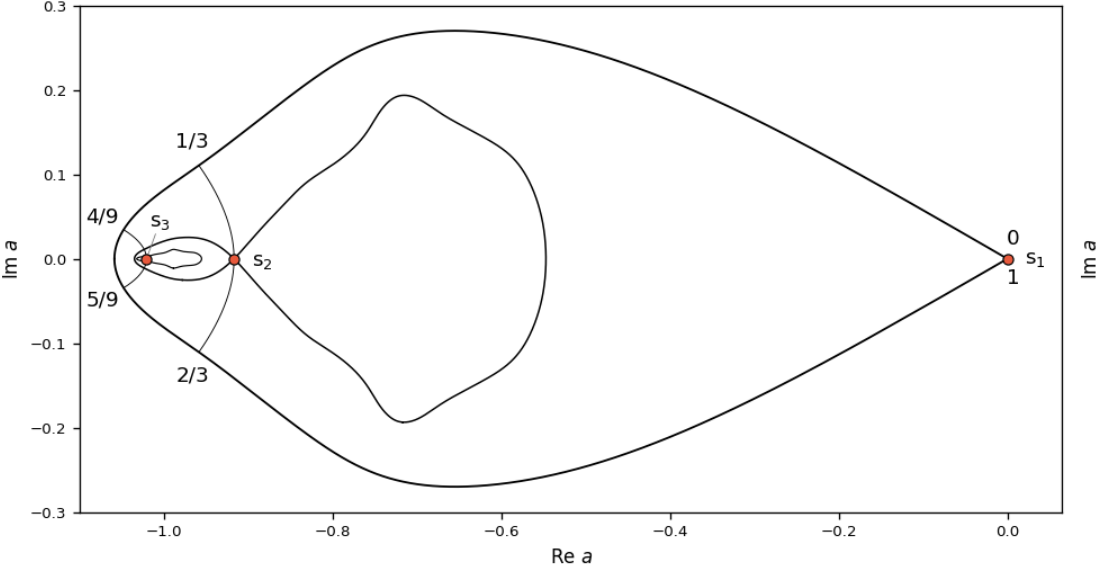}
\caption{Saddles $s_1$, $s_2$ and $s_3$, and their landing angles.}
\label{fig:saddles1}
\end{figure}

Given a finite word $\underline{w}$ over $\{0,1,2\}$, we write $\mathbb{T}_{\underline{w}}(\alpha)$ for the closure of the set of angles whose itinerary with respect to this partition begins with $\underline{w}$ (Section~\ref{subsec:itineraries}). For example, with $\alpha=0$ we have $\mathbb{T}_{11}(0)=[0,1/9]$ (see Figure~\ref{fig:partition}).

\begin{figure}
\includegraphics[height=5cm]{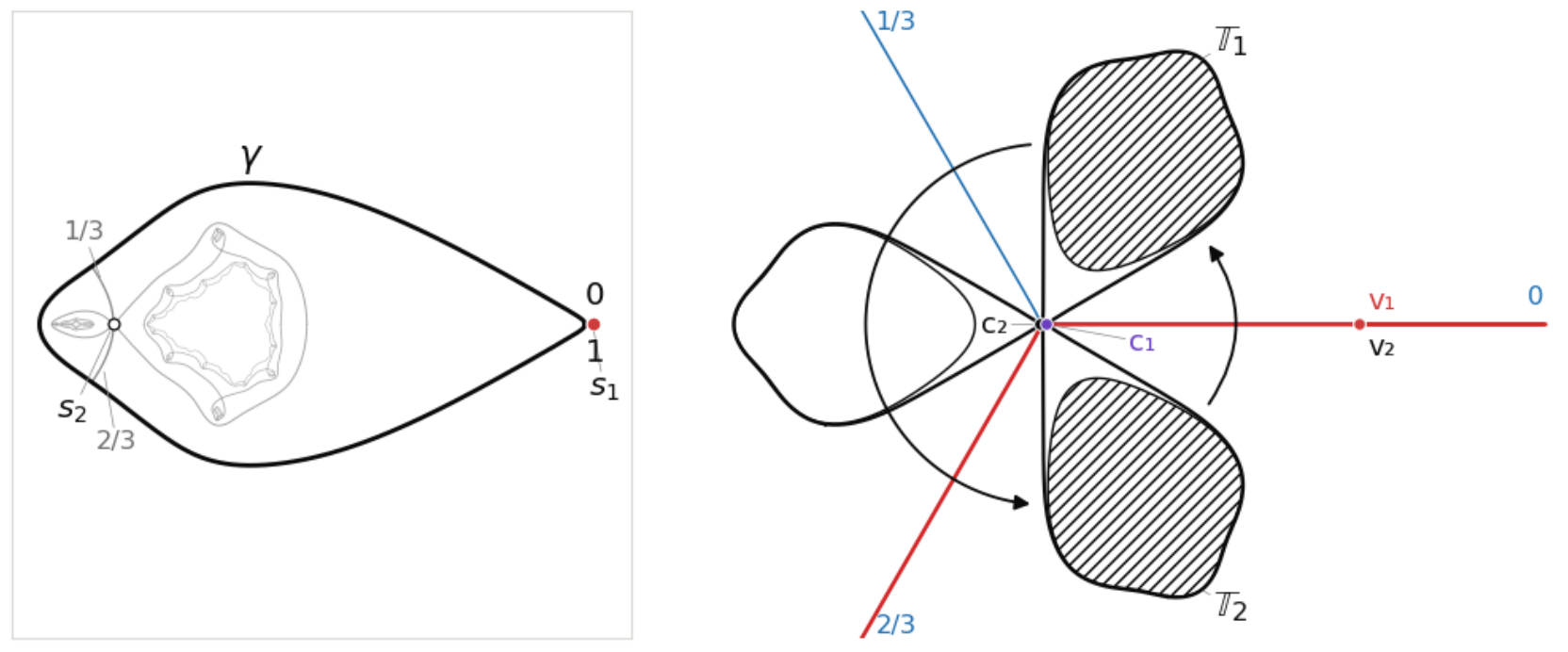} \\
\smallskip
\includegraphics[height=5cm]{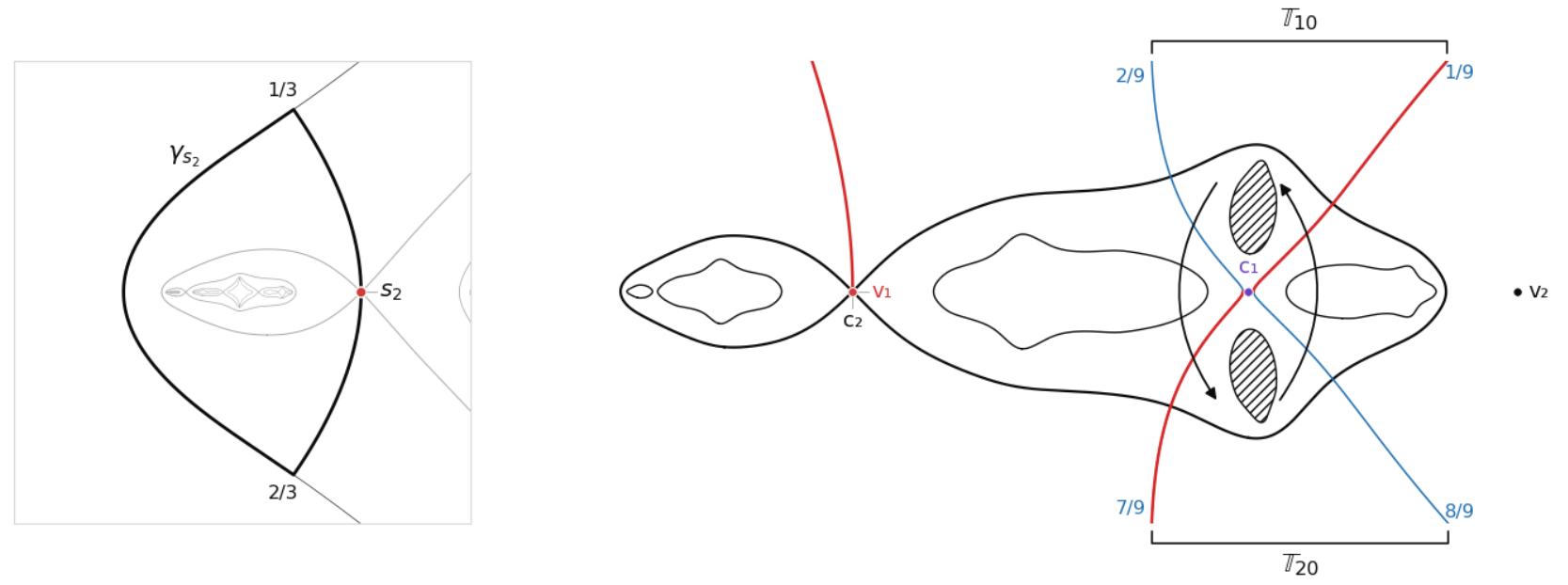} \\
\smallskip
\includegraphics[height=5cm]{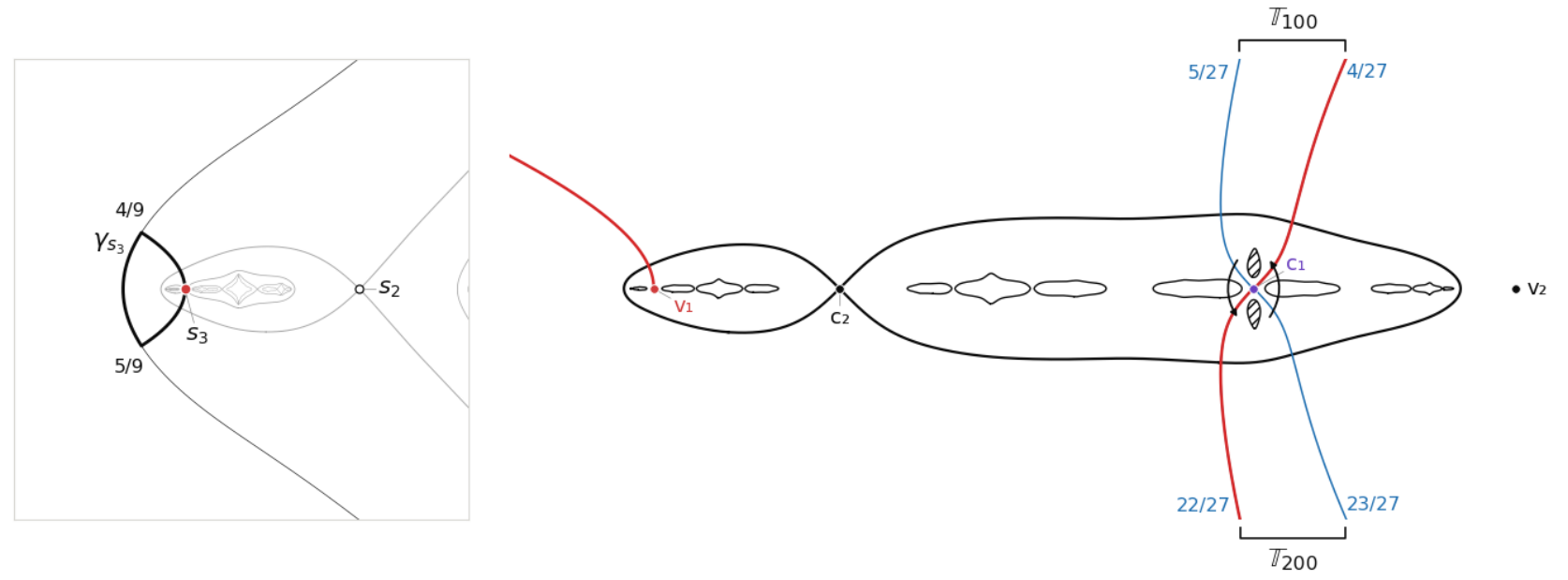} \\
\smallskip
\includegraphics[height=5cm]{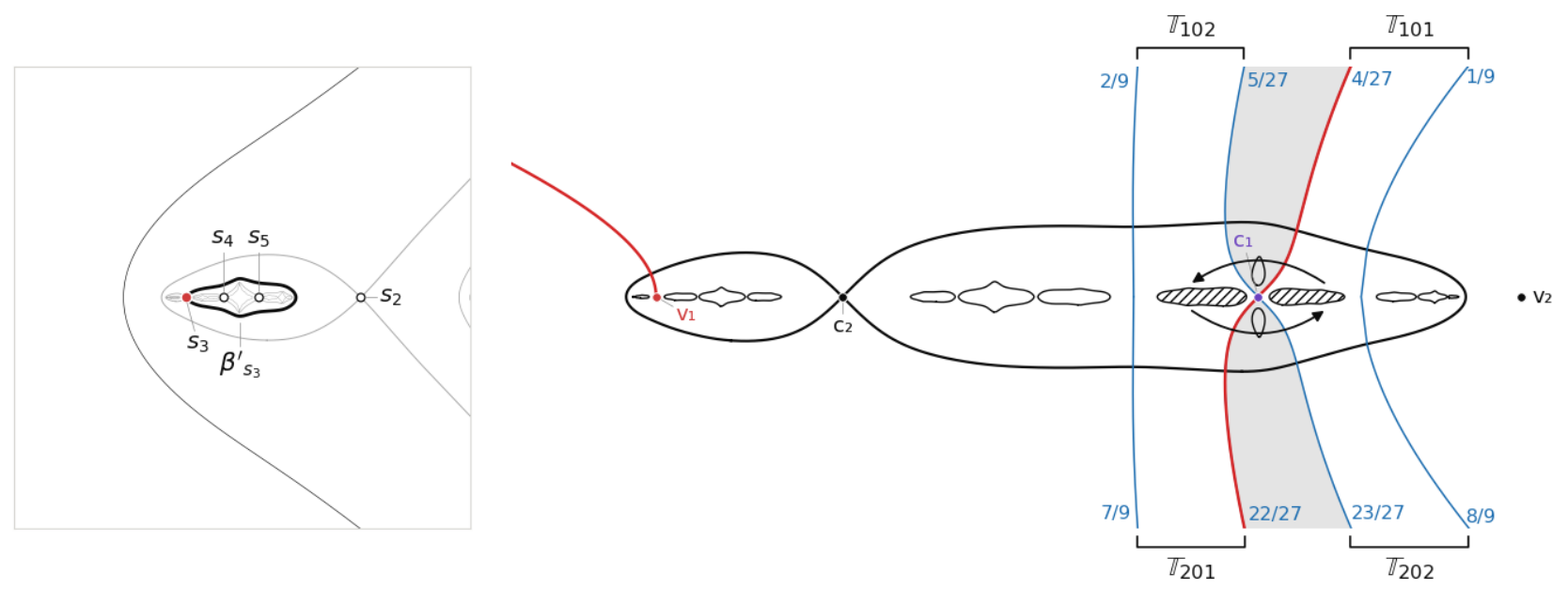}
\caption{Four types of loops and their monodromies. Hatched regions are exchanged by the action of the monodromy.}
\label{fig:action1}
\end{figure}

Let us examine some examples. Below, by the landing set of $\mathbb{T}_{\underline{w}}$ (or $\mathbb{T}_{\underline{w}}\cup\mathbb{T}_{\underline{w}'}$), we mean the part of the Julia set surrounded by a loop in an equipotential curve whose external angles form $\mathbb{T}_{\underline{w}}$ (or $\mathbb{T}_{\underline{w}}\cup\mathbb{T}_{\underline{w}'}$). All observations in the examples below are based on numerical computations. Those in Examples (2) and (3) will be justified by Theorem~\ref{thm:main} and Corollary~\ref{cor:monodromy}, and that in Example (4) by Theorem~\ref{thm:basic}. Example (1) concerns the point $s_1$, which does not lie in the slice. In each example we use the partition $\{\mathbb{T}_0,\mathbb{T}_1(\alpha),\mathbb{T}_2(\alpha)\}$ for $\alpha=\theta^-$ of the root of the loop, or, for the loop $\beta'_{s_3}$ of Example (4), which has no root, for the smallest parameter angle $\alpha=1/3$ along it: $\alpha=0$ for $s_1$, $\alpha=1/3$ for $s_2$ and for $\beta'_{s_3}$, and $\alpha=4/9$ for $s_3$.
\begin{enumerate}
\item Let $s_1$ be the point $a=0$ in the middle of Figure~\ref{fig:fiber}, where the three leaves are identified. It is not a saddle of $H$ in $S$, but we define $\Theta(s_1)=\{0,1\}$ and let $\gamma_{s_1}$ be the fundamental loop rooted at $s_1$. Set $\Pi_1(s_1)=[0,1]$ and $\mathbb{T}_\star\equiv[0,1/3]\sqcup[2/3,1]\subset\sigma^{-1}(\Pi_1(s_1))$. When the angle of the ray through $v_2$ varies through $[0,1]$, the angles of the two rays crashing at $c_2$ vary through $[0,1/3]$ and through $[2/3,1]$. Hence the two landing sets corresponding to $\mathbb{T}_1$ and $\mathbb{T}_2$ are exchanged (see Figure~\ref{fig:action1}~(a)). Thus the monodromy action along $\gamma_{s_1}$ is described by the marker set consisting of the empty word.
\item Let $s_2$ be the saddle with $\Theta(s_2)=\{1/3,2/3\}$ (see Figure~\ref{fig:saddles1}) and let $\gamma_{s_2}$ be the fundamental loop rooted at $s_2$. Set $\Pi_1(s_2)=[1/3,2/3]$ and $\mathbb{T}_\star\equiv[1/9,2/9]\sqcup[7/9,8/9]\subset\sigma^{-1}(\Pi_1(s_2))$. When the angle of the ray through $v_2$ varies through $[1/3,2/3]$, the angles of the two rays crashing at $c_2$ vary through $[1/9,2/9]$ and through $[7/9,8/9]$. Hence the two landing sets corresponding to $\mathbb{T}_{10}$ and $\mathbb{T}_{20}$ are exchanged (see Figure~\ref{fig:action1}~(b)). Thus the monodromy action along $\gamma_{s_2}$ is described by the marker set $\{0\}$.
\item Let $s_3$ be the saddle with $\Theta(s_3)=\{4/9,5/9\}$ (see Figure~\ref{fig:saddles1}) and let $\gamma_{s_3}$ be the fundamental loop rooted at $s_3$. As before, we observe that the two landing sets corresponding to $\mathbb{T}_{100}$ and $\mathbb{T}_{200}$ are exchanged (see Figure~\ref{fig:action1}~(c)). Hence the monodromy action along $\gamma_{s_3}$ is described by the marker set $\{00\}$.
\item Let $\beta'_{s_3}$ be the basic loop through $s_3$ on the ``opposite side'' of $\gamma_{s_3}$, homotopic to $\gamma_{s_2}\cdot(\gamma_{s_3})^{-1}$ (see Figure~\ref{fig:saddles1}). Note that $\beta'_{s_3}$ does not have a root. The two landing sets corresponding to $\mathbb{T}_{101}\cup\mathbb{T}_{102}$ and $\mathbb{T}_{201}\cup\mathbb{T}_{202}$ are exchanged (see Figure~\ref{fig:action1}~(d)). Hence the monodromy action along $\beta'_{s_3}$ is described by the marker set $\{01,02\}$.
\end{enumerate}

\begin{rmk}\label{rem:braid}
Along the large loop surrounding the entire trefoil, we numerically observed that the landing set for $\mathbb{T}_1$ and the landing set for $\mathbb{T}_2$ turn around the landing set for $\mathbb{T}_0$ exactly once and return to their original positions. In particular, the monodromy along this loop is trivial. This example suggests that it would be interesting to investigate the ``braid group action'' on the words over $\{0,1,2\}$. This question may be related to the notion of big mapping class groups in~\cite{C}.
\end{rmk}

\section{Kneading sequences and conspicuity}\label{sec:kneading}

In this section we associate the notion of a kneading sequence to each saddle of the parameter Green function $H$ and give a definition of its conspicuity.

Throughout, $G_1\equiv G_{a,b}(c_1)=\log\zeta$, which is constant on $\mathrm{BH}_\zeta$, and $h_n\equiv G_1/3^n$ for $n\ge 0$. We write $R(\alpha)$ for the parameter ray of angle $\alpha$, and say that an angle has \emph{level} $n$ if it is of the form $p/3^n$ with $3\nmid p$. We write $\Xi\subset\mathbb{T}$ for the set of angles of the form $p/3^k$ with $k\ge0$, that is, $0$ and the angles of finite level. Since $\sigma^{-1}(\Xi)=\Xi$, the orbit of an angle outside $\Xi$ never meets $\Xi$. An angle is \emph{preperiodic} if its orbit under $\sigma$ is finite, and \emph{strictly preperiodic} if moreover it is not periodic. We use the following facts from \cite[Sections 7 and 8]{BH2} throughout. The function $H$ is harmonic on $\mathrm{BH}_\zeta\cap\mathcal{S}_3$. Every saddle $s\in S$ lies at a level $h_N$ with $N\ge 1$, and has exactly two ascending gradient lines, which are the parameter rays $R(\theta^{\pm}_s)$. The angles $\theta^{\pm}_s$ have level $N$, and every angle of level $N$ is a landing angle of exactly one saddle.

For $s\in S$, by Proposition~\ref{prop:critrel} there is $N\ge 1$ with $f^{N}_{s}(c_2)=c_1$. Since $G(f(z))=3G(z)$, this is the integer with $H(s)=h_N$. We call $N$ the \emph{depth} of $s$ and denote it by $\mathrm{depth}(s)$. The \emph{wake} of $s$ is the closed region $W(s)\subset\mathrm{BH}_\zeta$ cut off by $R(\theta^-_s)\cup\{s\}\cup R(\theta^+_s)$ that contains the parameter rays with angles in $\Pi_1(s)$. Since parameter rays do not cross, two wakes are nested or have disjoint interiors, and so are the intervals $\Pi_1$.

\subsection{Itineraries and kneading sequences}\label{subsec:itineraries}
Let $\alpha\in\mathbb{T}$, and let $\{\mathbb{T}_0,\mathbb{T}_1(\alpha),\mathbb{T}_2(\alpha)\}$ be the partition of Section~\ref{subsec:monodromy}. Let $I_\alpha:\mathbb{T}\to\Sigma_3=\{0,1,2\}^{\mathbb{N}}$ be the itinerary map with respect to this partition: the $j$-th letter of $I_\alpha(\theta)$ is $\ell$ if $\sigma^j(\theta)\in\mathbb{T}_\ell(\alpha)$. It is defined outside the iterated preimages of the cut points $1/3$, $2/3$, $\alpha/3$ and $\alpha/3+2/3$. For every $\theta\in\mathbb{T}$, the one-sided limits
\[
I^+_\alpha(\theta)\equiv\lim_{\varepsilon\searrow0}I_\alpha(\theta+\varepsilon),\qquad
I^-_\alpha(\theta)\equiv\lim_{\varepsilon\searrow0}I_\alpha(\theta-\varepsilon)
\]
exist letter by letter and they agree with $I_\alpha(\theta)$ where it is defined. The angle-tripling map $\sigma$ maps $\mathbb{T}_0$ onto $\mathbb{T}$, $\mathbb{T}_2(\alpha)$ onto $\mathbb{T}$, and the two arcs $[\alpha/3,1/3]$ and $[2/3,\alpha/3+2/3]$ of $\mathbb{T}_1(\alpha)$ onto $[\alpha,1]$ and $[0,\alpha]$, and it is injective on the interior of each piece. Hence, by induction on the length of $w$, for every word $w$ the angles whose itinerary $I_\alpha$ begins with $w$ form a nonempty finite union of open arcs.

At a parameter on $R(\alpha)$, the rays of angles $1/3,2/3$ crash at $c_1$, and those of angles $\alpha/3,\alpha/3+2/3$ crash at $c_2$. The two curves they form cut the plane into three regions, which we label by $0,1,2$ as the angles of the rays in them. Below the level of $c_1$ the picture is as follows. The level set $\{G=G_1\}$ is a figure eight through $c_1$, and $\{G<G_1\}$ has two components, which we call $U_0$ and $U_1$, with $c_2\in U_1$. The rays with angles in $\mathbb{T}_0$ enter $U_0$ and the others enter $U_1$, so $J\cap U_0$ consists of the points with the letter $0$, and $J\cap U_1$ of those with the letters $1$ and $2$. The map $f$ sends $U_0$ conformally onto $D=\{G<3G_1\}$, and $U_1$ onto $D$ as a double cover branched over $v_2$. The two rays crashing at $c_2$ cut $U_1$ into two halves, with the letters $1$ and $2$, each of which is mapped homeomorphically onto $D$ minus the arc of the ray through $v_2$ above $v_2$. Coding the Julia set by these regions conjugates $f|_J$ to the shift, and a point of $J$ has the itinerary $I_\alpha$ of every ray landing at it~\cite{BDK}. We call this the \emph{natural coding} at the parameter. Over $\mathrm{BH}_\zeta\cap\mathcal{S}_3$ the Julia set moves by a holomorphic motion~\cite{MSS}. For a loop $\gamma$ based at a parameter on a parameter ray we always use the natural coding at the base point, so that $\rho(\gamma)$ is defined as in Section~\ref{subsec:monodromy}. Along a path consisting of points of parameter rays which does not meet $R(0)$, the cuts move continuously in $\{G>0\}$, away from $J$, so the natural code of a point followed by the holomorphic motion does not change. In particular, moving the base point along a parameter ray, or along an equipotential of large radius without crossing $R(0)$, does not change the monodromy. Across $R(0)$ this fails: the arc $[0,1/3]$ is part of $\mathbb{T}_2(\alpha)$ for $\alpha$ close to $1$, but of $\mathbb{T}_1(\alpha)$ for $\alpha$ close to $0$, so the natural codes change by the exchange of $1$ and $2$ at every entry.

We now compare the codings at two parameter angles. The following lemma explains why the monodromy never exchanges $0$ with $1$ or $2$, and it is the reason for the four-letter coding of Section~\ref{sec:return}.

\begin{lmm}\label{lem:switch}
Let $0\le\alpha<\alpha'<1$ and $\eta\in\mathbb{T}$. The $j$-th letters of $I_\alpha(\eta)$ and $I_{\alpha'}(\eta)$ differ if and only if $\sigma^j(\eta)\notin\mathbb{T}_0$ and $\sigma^{j+1}(\eta)\in(\alpha,\alpha')$. In that case the two letters are $1$ and $2$.
\end{lmm}

\begin{proof}
The two partitions differ only on the arcs $(\alpha/3,\alpha'/3)$ and $(\alpha/3+2/3,\alpha'/3+2/3)$, which lie in $\mathbb{T}_1(\alpha)\cap\mathbb{T}_2(\alpha')$ and in $\mathbb{T}_2(\alpha)\cap\mathbb{T}_1(\alpha')$ respectively. Tripling maps both onto $(\alpha,\alpha')$, and the third preimage of $(\alpha,\alpha')$ lies in $\mathbb{T}_0$.
\end{proof}

Now we show that the two rays of $s$ crash at $v_2$.

\begin{lmm}\label{lem:crash}
Let $s$ be a saddle of depth $N$. In the dynamical plane of $s$, the rays of angles $\theta^{\pm}_s$ both crash at $v_2$, and they are the only rays crashing at $v_2$ from above.
\end{lmm}

\begin{proof}
Let $\alpha=\theta^{\pm}_s$. Along $R(\alpha)$ the point $v_2$ lies on the ray of angle $\alpha$, at level $G(v_2)=3H$. A ray of an angle of level $N$ can crash only at a preimage of $c_1$ of order $N-1$, at level $3h_N$, since the preimages of $c_2$ lie at levels at most $H<3H$. As $R(\alpha)$ descends to $s$, the dynamical rays of angle $\alpha$ converge above every level larger than $3h_N$, since the B\"ottcher coordinate depends continuously on the parameter, and $v_2$ tends to $v_2(s)$, at level $3h_N$. Thus the ray of angle $\alpha$ at $s$ ends at $v_2(s)$. Since $c_2$ escapes, the orbit $v_2,f(v_2),\dots,f^{N-1}(v_2)=c_1$ does not meet $c_2$. Therefore $f^{N-1}$ maps a neighbourhood of $v_2$ homeomorphically onto a neighbourhood of $c_1$, at which exactly two rays, of angles $1/3$ and $2/3$, crash from above. Hence exactly two rays crash at $v_2$ from above, and they are those of angles $\theta^{\pm}_s$.
\end{proof}

Considering the itineraries of the landing angles of the saddle, we obtain the following.

\begin{prp}\label{prop:landing}
The angles $\theta^{\pm}_s$ have the same first $N-1$ letters with respect to the partition at $\theta^-_s$, and $\{\sigma^{N-1}(\theta^-_s),\sigma^{N-1}(\theta^+_s)\}=\{1/3,2/3\}$. Consequently $I^+(\theta^-_s)=I^-(\theta^+_s)$. Moreover $\theta^+_s$ is obtained from $\theta^-_s$ by pulling back the other point of $\{1/3,2/3\}$ along these $N-1$ letters.
\end{prp}

\begin{proof}
For $j\le N-2$ both rays of angles $\sigma^j(\theta^{\pm}_s)$ end at $f^{j}(v_2)$, by the previous Lemma, which is neither $c_1$ nor $c_2$. Rays do not cross the cuts, so both lie in the region containing $f^{j}(v_2)$ and have the same letter. The rays crashing at $c_1$ are those of angles $1/3$ and $2/3$. The last letter of both $I^+(\theta^-_s)$ and $I^-(\theta^+_s)$ is the letter of $1/3+\varepsilon$ or $2/3-\varepsilon$ for small $\varepsilon>0$, which is $0$, if $\sigma^{N-1}(\theta^-_s)=1/3$, and the letter of $2/3+\varepsilon$ or $1/3-\varepsilon$, which is $1$, otherwise. The pull-back is unique since $\sigma$ is injective on each piece.
\end{proof}

We can now compute a single word associated to saddles which will later allow us to characterise the monodromy action. 

\begin{dfn}\label{def:kneading}
The \emph{kneading sequence} of a saddle $s$ of depth $N$ is the common word $K(s)=k_0\cdots k_{N-1}\equiv I^+(\theta^-_s)=I^-(\theta^+_s)$. Its last letter $k_{N-1}$ is $0$ or $1$.
\end{dfn}

\subsection{The orbit of the leaf and conspicuity}\label{subsec:leaf}
Throughout this subsection, $s$ is a saddle of depth $N$, $K=K(s)$ and $\theta^{\pm}=\theta^{\pm}_s$. For $1\le n\le N-1$, let $A_n$ be the open arc running anticlockwise from $\sigma^n(\theta^-)$ to $\sigma^n(\theta^+)$. The following lemma says that the orbit of the leaf of $s$ never returns to its wake. This allows us to obtain equality in Theorem \ref{thm:main} (compare \cite[Remark 4.3]{IR1}),.

\begin{lmm}\label{lem:minor}
For $1\le m\le N-1$, the points $\sigma^m(\theta^{\pm})$ lie outside $\mathrm{int}\,\Pi_1(s)$. Consequently, for $1\le m\le N-1$, either $A_m\supseteq \mathrm{int}\,\Pi_1(s)$ or $A_m\cap \mathrm{int}\,\Pi_1(s)=\emptyset$.
\end{lmm}

\begin{proof}
We work in the dynamical plane of $s$. By Lemma~\ref{lem:crash}, the rays of angles $\theta^{\pm}$ crash at $v_2$. Let $\Gamma$ be the union of these two rays and $v_2$, and let $D$ be the component of $\mathbb{C}\setminus\Gamma$ containing the rays with angles in $\mathrm{int}\,\Pi_1(s)$. For $1\le m\le N-1$, the rays of angles $\sigma^m(\theta^{\pm})$ crash at $y_m=f^{m}(v_2)$, which does not belong to $\Gamma$, since $v_2$ is not periodic and a ray contains no crash point other than its end. Hence $\sigma^m(\theta^-)\in \mathrm{int}\,\Pi_1(s)$ holds if and only if $y_m\in D$, which in turn holds if and only if $\sigma^m(\theta^+)\in \mathrm{int}\,\Pi_1(s)$. It therefore suffices to show that $y_m\notin D$ for $1\le m\le N-1$.

We first bound the length $|\Pi_1(s)|$ of $\Pi_1(s)$. The four rays of angles $\theta^{\pm}/3$ and $\theta^{\pm}/3+2/3$ crash at $c_2$, which does not belong to $\Gamma$, so these rays lie on one side of $\Gamma$. Since $\theta^-/3\notin \mathrm{int}\,\Pi_1(s)$, none of their angles lies in $\mathrm{int}\,\Pi_1(s)$. This gives $\theta^+\le3\theta^-$ and $\theta^+\le\theta^-/3+2/3$, and hence $|\Pi_1(s)|\le1/2$.

Suppose now that $y_m\in D$ for some $m\ge1$, and take the minimal such $m$. Put $W_m=D$, and for $j=m-1,\dots,0$ let $W_j$ be the component of $f^{-1}(W_{j+1})$ containing $y_j$. We claim that $W_j$ contains no critical value for $1\le j\le m$. Indeed, if $v_2\in W_j$, then $y_{m-j}\in D$, which contradicts the minimality of $m$ when $1\le m-j\le m-1$, and is impossible when $j=m$ since $v_2\in\Gamma$. On the other hand, $v_1$ lies on the ray of angle $0$, since $\varphi(v_1)=\zeta^3>0$, and hence so does $f^{m-j}(v_1)$. This ray lies outside $D$ since $0\notin \mathrm{int}\,\Pi_1(s)$ and this proves the claim. By induction we see that each $W_j$ is simply connected, so that $f^{m}:W_0\to D$ is conformal. Near $\infty$ the map $f^{m}$ is $z\mapsto z^{3^m}$ in the B\"ottcher coordinate, and hence there $W_0$ is a single sector of angular width $|\Pi_1(s)|/3^m$.

We now derive a contradiction. We have $v_2=y_0\in W_0$ and $\partial W_0\subseteq f^{-m}(\Gamma)$, and the set $f^{-m}(\Gamma)$ consists of preimages of $v_2$ and of rays with angles $\beta$ such that $\sigma^m(\beta)\in\{\theta^{\pm}\}$. The rays of angles $\theta^{\pm}$ are not among the latter, since $v_2$ is not periodic. Moreover, they contain no crash point except $v_2$, and $v_2\notin f^{-m}(v_2)$. Hence they do not meet $\partial W_0$, and since they reach $v_2\in W_0$, they lie in $W_0$. Then $\theta^{\pm}$ lie in a sector of length $|\Pi_1(s)|/3^m$, which would contain one of the two arcs between them. Since these arcs have lengths $|\Pi_1(s)|$ and $1-|\Pi_1(s)|\ge1/2$, this is impossible.

Finally, the second statement follows, since ray pairs crashing at different points do not cross and both end points of $A_m$ lie outside $\mathrm{int}\,\Pi_1(s)$.
\end{proof}

Now we introduce the notion of conspicuousness for the Branner-Hubbard slice. Here saddles are the appropriate analogue of hyperbolic components from~\cite{IR1}.

\begin{dfn}\label{def:conspicuous}
Let $s$ and $s'$ be two saddles of $H$. We say that $s'$ is \emph{conspicuous} to $s$ and write $s'\triangleright s$ if the following conditions are satisfied:
\begin{enumerate}\renewcommand{\theenumi}{\roman{enumi}}\renewcommand{\labelenumi}{\textup{(\theenumi)}}
\item $\Pi_1(s')\subset\Pi_1(s)$,
\item $\mathrm{depth}(s')\le\mathrm{depth}(s)$,\footnote{Condition (ii) is different from the one in~\cite{IR1}, but it coincides with the original definition in~\cite{Li}.}
\item there is no saddle $s''$ such that $\Pi_1(s')\subset\Pi_1(s'')\subset\Pi_1(s)$ with $\mathrm{depth}(s'')<\mathrm{depth}(s')$.
\end{enumerate}
\end{dfn}

To study the basic loop rooted at $s$, we remove from $\Pi_1(s)$ the intervals of the largest saddles conspicuous to $s$, as follows.

\begin{dfn}\label{def:lobeangles}
Let $s$ be a saddle. A saddle $t\ne s$ with $t\triangleright s$ is an \emph{outermost conspicuous saddle} of $s$ if $\Pi_1(t)$ is not contained in $\Pi_1(t')$ for any other saddle $t'\ne s$ with $t'\triangleright s$. The \emph{lobe angles} of $s$ form the set
\[
A(\Lambda_s)=\Pi_1(s)\setminus\bigcup_t\mathrm{int}\,\Pi_1(t),
\]
where $t$ runs over the outermost conspicuous saddles of $s$.
\end{dfn}

Equivalently, the outermost conspicuous saddles of $s$ are the saddles $t\ne s$ of depth at most $\mathrm{depth}(s)$ whose intervals are maximal among the intervals of such saddles which lie in $\Pi_1(s)$. Indeed, such a saddle $t$ is conspicuous to $s$, since by maximality no saddle of smaller depth has an interval strictly between $\Pi_1(t)$ and $\Pi_1(s)$. It is also outermost, since every saddle $t'\ne s$ with $t'\triangleright s$ has depth at most $\mathrm{depth}(s)$. Conversely, the interval of an outermost conspicuous saddle lies in the interval of such a maximal saddle, which is conspicuous to $s$, so the two saddles coincide. In particular, every saddle $t\ne s$ of depth at most $\mathrm{depth}(s)$ whose interval lies in $\Pi_1(s)$ is an outermost conspicuous saddle of $s$ or lies in the wake of one.

In Section~\ref{subsec:components} we show that $A(\Lambda_s)$ is the set of angles of the parameter rays that meet the \emph{lobe} $\Lambda_s$, a component of $\{H<h_N\}\cap\mathcal{S}_3$ adjacent to $s$. The next lemma shows that $\Pi_1(s)$ splits into the lobe angles of the saddles conspicuous to $s$. So every angle of $\Pi_1(s)\setminus\Xi$ is a lobe angle of exactly one conspicuous saddle. 

\begin{lmm}\label{lem:lobearcs}
We have the following.
\begin{enumerate}\renewcommand{\theenumi}{\alph{enumi}}\renewcommand{\labelenumi}{\textup{(\theenumi)}}
\item Each component arc of $A(\Lambda_s)$ has closure ${[i/3^N,(i+1)/3^N]}$ for some ${i\in\mathbb{Z}}$.
\item The lobe angles of the conspicuous saddles tile $\Pi_1(s)$, that is, 
\[\Pi_1(s)\setminus\Xi=\bigsqcup_{s'\triangleright s}A(\Lambda_{s'})\setminus\Xi.\]
\end{enumerate}
\end{lmm}

\begin{proof}
(a) Note first that the end points of the arcs have level $\le N$. Suppose that an angle of level $k\le N$ lies inside an arc. By \cite[Proposition 7.1]{BH2} it is a landing angle of a saddle of depth $k$, whose interval $\Pi_1$ contains this angle as an end point interior to $\Pi_1(s)$, and therefore lies in $\Pi_1(s)$. Such a saddle is either outermost or lies inside an outermost interval, so its angle cannot be interior to $A(\Lambda_s)$, a contradiction. Hence each arc has its end points in $3^{-N}\mathbb{Z}$ and no point of $3^{-N}\mathbb{Z}$ inside, which means that its end points are consecutive points of $3^{-N}\mathbb{Z}$.

(b) By definition, $\Pi_1(s)$ is the union of $A(\Lambda_s)$ and the intervals $\Pi_1(t)$ of the outermost conspicuous saddles $t$. We claim that the saddles $s'\triangleright s$ with $\Pi_1(s')\subseteq\Pi_1(t)$ are exactly the saddles $s'\triangleright t$. To see this, note that a saddle strictly between $s'\subseteq\Pi_1(t)$ and $s$ either lies strictly between $s'$ and $t$, or is $t$ itself, or lies strictly between $t$ and $s$, in which case it has depth $>N$. Hence the two depth conditions agree, and the claim follows. Applying the same argument to each $t$ and repeating, we obtain the tiling. The process stops, since there are only finitely many saddles of bounded depth. The pieces of this decomposition meet only at end points of the intervals $\Pi_1(t)$, which lie in $\Xi$.
\end{proof}

\section{Lobe angles}\label{sec:lobes}

In this section we relate the configuration of the dynamical plane to the configuration of the parameter plane using the theory of patterns and the parapattern of Branner and Hubbard \cite[Section 7]{BH2}. Roughly speaking, the pattern of a parameter is a model of the part of the dynamical plane lying above the level of the critical value $v_2$, and the parapattern records where $v_2$ sits in this model. Together they allow us to study a neighbourhood of a level set of $H$ in the parameter plane on a fixed Riemann surface.

\subsection{The parameter plane}\label{subsec:parameter}

Let $\lambda\in\mathrm{BH}_\zeta\cap\mathcal{S}_3$ with $h_{M+1}\le H(\lambda)<h_M$. There is a pattern $\mathcal{P}(\lambda)$ of depth $M+1$, a planar Riemann surface with a harmonic function $h_{\mathcal{P}(\lambda)}$, and an analytic isomorphism $\Phi_\lambda$ from $\{G>H(\lambda)\}$ onto $\{h_{\mathcal{P}(\lambda)}>H(\lambda)\}\subseteq\mathcal{P}(\lambda)$ which extends the B\"ottcher coordinate and satisfies $h_{\mathcal{P}(\lambda)}\circ\Phi_\lambda=G$ \cite[Theorem 3.1 and Corollary 3.3]{BH2}. Since $\Phi_\lambda$ is conformal and preserves the harmonic functions, it maps each dynamical ray onto the ascending gradient line of $h_{\mathcal{P}(\lambda)}$ with the same argument. The critical value $v_2$, which lies at the level $3H(\lambda)$, is mapped to a point $\Phi_\lambda(v_2)$ of the critical-value annulus $B_M(\mathcal{P}(\lambda))$.

Branner and Hubbard show that the position of this point determines the parameter. More precisely, by \cite[Theorem 8.2]{BH2}, the map $\lambda\mapsto\Phi_\lambda(v_2)$ is a homeomorphism, analytic in the interior, from $\mathrm{BH}_\zeta\cap\mathcal{S}_3$ onto the \emph{parapattern}, and $3H(\lambda)=h_{\mathcal{P}(\lambda)}(\Phi_\lambda(v_2))$. The parapattern is glued from open sets $V(\mathcal{P})$, one for each pattern $\mathcal{P}$ of depth $m\ge1$ \cite[Sections 2.8 and 7.1]{BH2}. Here $V(\mathcal{P})$ consists of $B_{m-1}(\mathcal{P})$ and the points of $\mathcal{P}$ inside it. Each annulus of $V(\mathcal{P})$ inside $B_{m-1}(\mathcal{P})$ is identified with $B_m(\mathcal{P}')$ for a pattern $\mathcal{P}'$ of depth $m+1$ truncating to $\mathcal{P}$, and $V(\mathcal{P})$ and $V(\mathcal{P}')$ meet only if one of $\mathcal{P},\mathcal{P}'$ truncates to the other. Thus the parameter plane is described level by level, and the annulus $B_{m-1}(\mathcal{P})$ of a pattern of depth $m$ is a model for a region of parameters. Each deeper pattern refining $\mathcal{P}$ appears as a smaller annulus inside it.

We shall use the following consequences. Let $n\ge0$. A parameter $\lambda$ with $H(\lambda)<h_n$ has a pattern of depth at least $n+1$, and since two charts $V(\mathcal{P})$ and $V(\mathcal{P}')$ meet only if one of the patterns truncates to the other, the truncation to depth $n+1$ of $\mathcal{P}(\lambda)$ is locally constant on $\{H<h_n\}\cap\mathcal{S}_3$. Moreover, the parameters whose pattern truncates to a given pattern form a connected set, and each component $\Lambda$ of $\{H<h_n\}\cap\mathcal{S}_3$ consists of the parameters whose pattern truncates to one pattern $\mathcal{P}$ of depth $n+1$.  We call this the pattern of $\Lambda$. The map $\lambda\mapsto\Phi_\lambda(v_2)$ sends the \emph{collar} $\Lambda\cap\{H>h_{n+1}\}$ conformally onto the annulus $B_n(\mathcal{P})$.  For a parameter $\lambda$ in the collar, no critical point of $G$ lies at a level between $h_n$ and the level $3H(\lambda)$ of the critical value $v_2$, and it is in the collar that we shall compare the parameter plane with the dynamical plane.

On the chart of a pattern $\mathcal{P}$, the map $\lambda\mapsto\Phi_\lambda(v_2)$ is conformal and $H=\frac13h_{\mathcal{P}}(\Phi_\lambda(v_2))$. The gluing maps preserve the harmonic functions and so the ascending gradient line of $H$ from $\lambda$ corresponds to that of $h_{\mathcal{P}(\lambda)}$ from $\Phi_\lambda(v_2)$. The critical points of $h_{\mathcal{P}}$ are the iterated preimages of its critical point at level~$1$ \cite[Section 2.4]{BH2}, and under $\Phi_\lambda$ they correspond to the preimages of $c_1$ above level $H(\lambda)$.

Recall that a parameter $\lambda$ lies on a parameter ray when $v_2$ lies on a dynamical ray which has not crashed, that is, when the ascending gradient line of $G$ from $v_2$ meets no critical point of $G$. Under $\Phi_\lambda$ and the chart, this line corresponds to the ascending gradient line of $H$ from $\lambda$, whose points are parameters at which $v_2$ lies on the dynamical ray with the same argument. Thus $\lambda$ lies on a parameter ray exactly when the ascending gradient line of $H$ from $\lambda$ meets no saddle, and this line is then part of the parameter ray $R(\alpha(\lambda))$, where the \emph{parameter angle} $\alpha(\lambda)$ is the argument of $\Phi_\lambda(v_2)$. In particular, a parameter which does not lie on a parameter ray lies on a descending gradient line of $H$ from a saddle.

The following lemma collects the other facts about parameter rays which we need. Part~(c) describes how the parameter angle jumps near a saddle, and these jumps drive the arguments about lobes below.

\begin{lmm}\label{lem:rays}
We have the following.
\begin{enumerate}\renewcommand{\theenumi}{\alph{enumi}}\renewcommand{\labelenumi}{\textup{(\theenumi)}}
\item On the union of the parameter rays, the parameter angle varies continuously. Along a level curve of $H$, oriented so that $\{H<\mathrm{const}\}$ lies on its left, it increases strictly.
\item The region $\{h_1<H<G_1\}$ contains no saddle, and $\lambda\mapsto\varphi_\lambda(v_2)$ maps it conformally onto the annulus $\{e^{G_1}<|w|<e^{3G_1}\}$. In particular, the level curves of $H$ in this region are circles, on which $\alpha$ is a coordinate.
\item Let $q$ be a saddle of depth $k$. There is a local coordinate $w$ at $q$ in which $H=h_k+\mathrm{Re}(w^2)$. The two gradient lines ascending from $q$ are the rays $R(\theta^{\pm}_q)$, and exactly one of the two descending lines, which we call the \emph{inner} one, lies in $W(q)$. The parameter angle jumps across each descending line. Precisely, let $y$ be a point of a descending line of $q$ such that no saddle lies on this line between $q$ and $y$. As $\lambda\to y$ through parameters on parameter rays, $\alpha(\lambda)$ tends to $\theta^-_q$ from one side of the line and to $\theta^+_q$ from the other, from inside $\Pi_1(q)$ for the inner line and from outside $\Pi_1(q)$ for the outer one.
\end{enumerate}
\end{lmm}

\begin{proof}
(a) For large $k$, the point $f^{k}_\lambda(v_2)$ lies above the level $G(c_1)$, where the B\"ottcher coordinate depends holomorphically on both the parameter and the point. Continuing the branch of $\varphi_\lambda(f^{k}_\lambda(v_2))^{1/3^k}$ along the ray through $v_2$, we obtain a holomorphic function $\Phi(\lambda)=\varphi_\lambda(v_2)$ near any parameter on a parameter ray, with $\log\Phi=3H+2\pi i\alpha$. The monotonicity of $\alpha$ along level curves of $H$ is then a consequence of the Cauchy--Riemann equations.

(b) In this region $v_2$ lies above $G_1$, so $\mathcal{P}(\lambda)$ is the unique pattern of depth $1$, and $\Phi_\lambda(v_2)$ runs over its critical-value annulus, which is a round annulus in the B\"ottcher coordinate \cite[Section 2.2]{BH2}.

(c) Near $q$ we can write $H=h_k+\mathrm{Re}\,F$ with $F$ holomorphic. Since $q$ has exactly two ascending gradient lines \cite[Proposition 7.1]{BH2}, $F$ vanishes at $q$ to order exactly $2$, and hence $F=w^2$ in a suitable coordinate $w$. Then the ascending lines lie along the real axis, which bounds $W(q)$ near $q$, and the descending lines lie along the imaginary axis. By the continuous dependence of the gradient flow, the ascending line from $\lambda$ passes close to $q$ and leaves along a hyperbola $\mathrm{Im}(w^2)=\mathrm{const}$ close to the positive or the negative real axis, according to the side of the descending line on which $\lambda$ lies. It then passes close to a point of $R(\theta^+_q)$ or of $R(\theta^-_q)$, where $\alpha$ is continuous by part (a). Finally, parameters close to the inner line lie in $W(q)$, and a parameter ray in $W(q)$ cannot cross $\partial W(q)$ and reaches the region $\{H>h_1\}$, so its angle lies in $\Pi_1(q)$ by (b).
\end{proof}

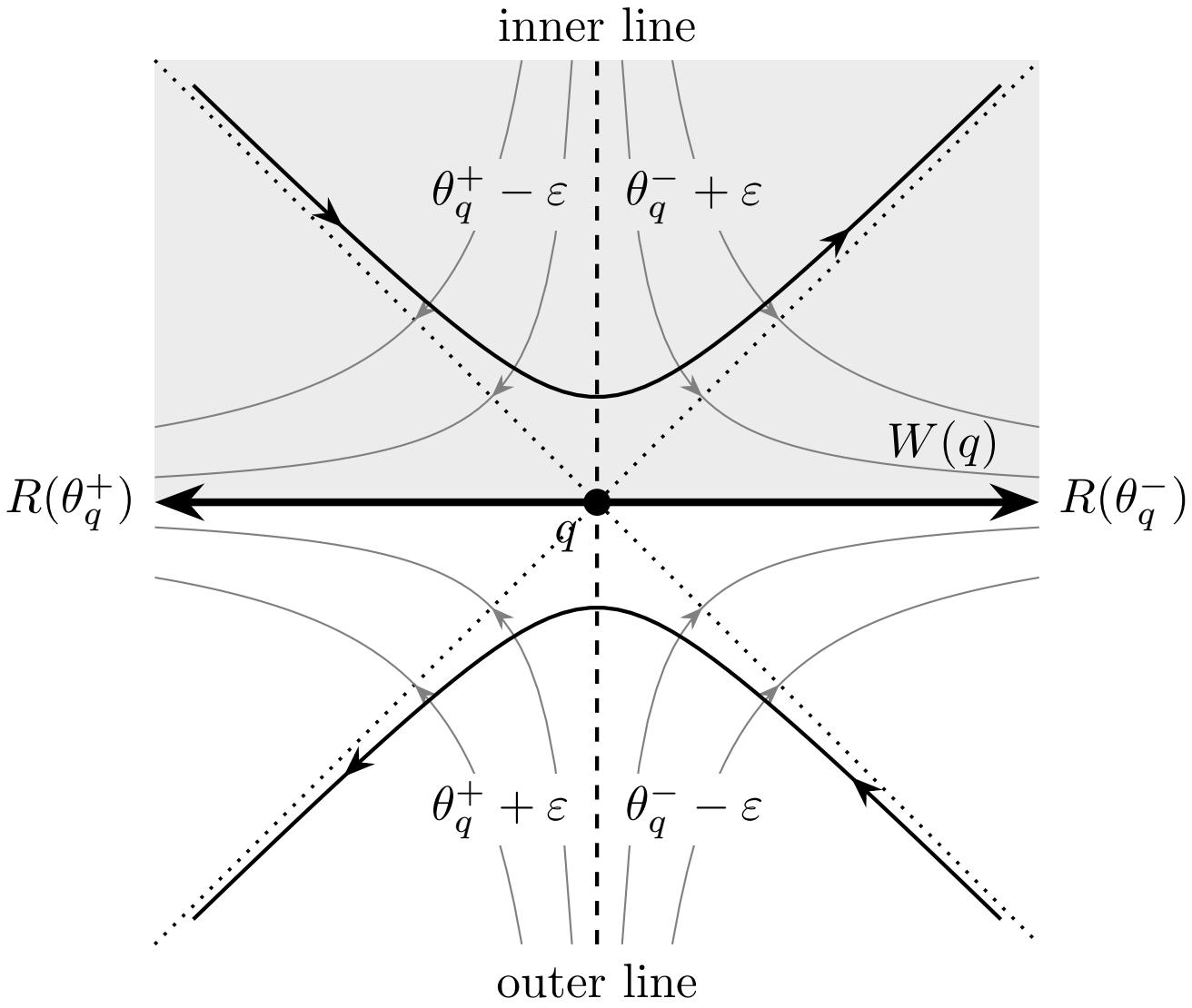
\begin{figure}[t]
\centering
\begin{tikzpicture}[line width=0.7pt,>=Stealth,font=\small,scale=1.4]
\fill[gray!15] (-2.3,0) rectangle (2.3,2.3);
\draw[dotted] (-2.3,-2.3) -- (2.3,2.3) (-2.3,2.3) -- (2.3,-2.3);
% ascending gradient lines: the hyperbolas Im(w^2)=const, oriented upwards in H
\foreach \c in {0.3,0.9}{
  \foreach \sx/\sy in {1/1,-1/1,1/-1,-1/-1}{
    \draw[gray,thin,postaction={decorate},decoration={markings,mark=at position 0.5 with {\arrow{>}}}]
      plot[domain={\c/2.3}:2.3,samples=50,variable=\t] ({\sx*\t},{\sy*\c/\t});
}}
% the rays (ascending lines from q) and the descending lines
\draw[line width=1.6pt,->] (0,0) -- (2.3,0);
\draw[line width=1.6pt,->] (0,0) -- (-2.3,0);
\draw[thick,dashed] (0,-2.3) -- (0,2.3);
% the level curve H = h_k - eps, oriented with {H < h_k - eps} on its left
\draw[thick,postaction={decorate},decoration={markings,mark=at position 0.2 with {\arrow{>}},mark=at position 0.8 with {\arrow{>}}}]
  plot[domain=-2.1:2.1,samples=60,variable=\t] ({\t},{sqrt(\t*\t+0.3)});
\draw[thick,postaction={decorate},decoration={markings,mark=at position 0.2 with {\arrow{>}},mark=at position 0.8 with {\arrow{>}}}]
  plot[domain=-2.1:2.1,samples=60,variable=\t] ({-\t},{-sqrt(\t*\t+0.3)});
\fill (0,0) circle (2pt);
\node[below left] at (0,0) {$q$};
\node[anchor=west] at (2.3,0) {$R(\theta^-_q)$};
\node[anchor=east] at (-2.3,0) {$R(\theta^+_q)$};
\node[anchor=south] at (0,2.3) {inner line};
\node[anchor=north] at (0,-2.3) {outer line};
\node at (1.8,0.3) {$W(q)$};
% the angles of the parameter rays beside the descending lines (epsilon > 0 small)
\tikzset{lim/.style={fill=gray!15,inner sep=1.5pt}}
\node[lim,anchor=east] at (-0.1,1.6) {$\theta^+_q-\varepsilon$};
\node[lim,anchor=west] at (0.1,1.6) {$\theta^-_q+\varepsilon$};
\node[fill=white,inner sep=1.5pt,anchor=west] at (0.1,-1.6) {$\theta^-_q-\varepsilon$};
\node[fill=white,inner sep=1.5pt,anchor=east] at (-0.1,-1.6) {$\theta^+_q+\varepsilon$};
\end{tikzpicture}
\caption{The local picture at a saddle $q$ of depth $k$, in the coordinate $w$ with $H=h_k+\mathrm{Re}(w^2)$. Each label gives the angle of the parameter rays beside it, for $\varepsilon>0$.}\label{fig:saddle}
\end{figure}

Parts (a) and (c) together determine the direction of the jumps (Figure~\ref{fig:saddle}), and since this is used repeatedly below, we make it explicit. Let $q$ be a saddle of depth $k$, and follow a level curve of $H$ just below $h_k$ near $q$, oriented so that the region where $H$ is smaller lies on its left. Along its arcs on parameter rays the angle increases, by part~(a), so on each side of a descending line of $q$ the angle approaches its limit from below. At the outer line, outside $W(q)$, the limits are approached from outside $\Pi_1(q)$ by part~(c). So the angle increases to $\theta^-_q$, and after the line it starts again just above $\theta^+_q$: it jumps \emph{forward} across $\Pi_1(q)$. At the inner line, inside $W(q)$, the limits are approached from inside $\Pi_1(q)$. So the angle increases to $\theta^+_q$ and starts again just above $\theta^-_q$: it jumps \emph{backward} across $\Pi_1(q)$. In particular, a backward jump at the inner line of $q$ can only occur in a region which meets $W(q)$.

\subsection{Components and lobes}\label{subsec:components}

We now turn to the components of the sublevel sets of $H$. Let $n\ge1$, and let $\Lambda$ be a component of $\{H<h_n\}\cap\mathcal{S}_3$. The first observation is that the wakes of the saddles of depth at most $n$ do not cut through $\Lambda$. Indeed, let $r$ be such a saddle. Along each of the two rays $R(\theta^{\pm}_r)$, the function $H$ decreases towards $r$, where it equals $h_{\mathrm{depth}(r)}\ge h_n$. So $H\ge h_n$ on $\partial W(r)=R(\theta^-_r)\cup\{r\}\cup R(\theta^+_r)$, and the connected set $\Lambda\subseteq\{H<h_n\}$ lies either inside or outside $W(r)$. Since wakes are nested or disjoint, the wakes of depth at most $n$ which contain $\Lambda$ form a chain, which is finite, as there are only finitely many saddles of depth at most $n$. There are two cases.

In the \emph{wake case}, $\Lambda$ lies in the wake of some saddle of depth $\le n$, and we let $q=q(\Lambda)$ be the one with the smallest wake. We let $A(\Lambda)$ be $\Pi_1(q)$ minus the interiors of the intervals $\Pi_1(u)$ of the saddles $u\ne q$ of depth $\le n$ whose intervals are maximal in $\Pi_1(q)$, and put $\theta_\Lambda=\theta^-_q$. If $q$ has depth $n$, these saddles $u$ are the outermost conspicuous saddles of $q$, so that $A(\Lambda)$ is the set of lobe angles of $q$. In the \emph{exterior case}, $\Lambda$ lies in no wake of a saddle of depth $\le n$, and we let $A(\Lambda)$ be $\mathbb{T}$ minus the interiors of the intervals $\Pi_1(u)$ of the saddles $u$ of depth $\le n$ whose intervals are maximal, and put $\theta_\Lambda=0$. In both cases $\theta_\Lambda$ is the smallest angle of $A(\Lambda)\subset[0,1)$.

For example, at the level $h_1$ the only saddle of depth $1$ is $s_2$, with $\Theta(s_2)=\{1/3,2/3\}$. We shall see that there are then two components: one in the wake case, with $A(\Lambda)=\Pi_1(s_2)=[1/3,2/3]$, and one in the exterior case, with $A(\Lambda)=[2/3,1]\cup[0,1/3]$. At the level $h_3$, the component with $q(\Lambda)=s$ for $s=\{10/27,17/27\}$ has $A(\Lambda)=[10/27,11/27]\cup[16/27,17/27]$, since the only saddle of depth at most $3$ whose interval is maximal in $\Pi_1(s)$ is $t=\{11/27,16/27\}$. The component with $q(\Lambda)=s_2$ at the same level has $A(\Lambda)=[9/27,10/27]\cup[17/27,18/27]$, since $\Pi_1(s)$ is the only maximal interval in $\Pi_1(s_2)$.

For a saddle $q$ of depth at most $n$, the inner descending line of $q$ leaves $q$ into $W(q)$, by Lemma~\ref{lem:rays}(c). Its part below the level $h_n$ is connected and lies in $\{H<h_n\}\cap\mathcal{S}_3$, since $H$ decreases along it, so it lies in a single component, which we denote by $\Lambda^{(n)}_q$.

Now let $s$ be a saddle of depth $N$ and take $n=N$. Then the whole inner descending line of $s$ apart from $s$ lies below $h_N$, and $\Lambda^{(N)}_s$ is the component containing it. This component can also be described locally at $s$. Let $w$ be the coordinate of Lemma~\ref{lem:rays}(c), so that $H=h_N+\mathrm{Re}(w^2)$, and let $D=\{|w|<\varepsilon\}$ be a small disc about $s$. Then $D\cap\{H<h_N\}=\{\mathrm{Re}(w^2)<0\}$ consists of two open sectors, about the positive and the negative imaginary axis, and each contains an initial segment of one descending line of $s$. The rays $R(\theta^\pm_s)$ leave $s$ along the real axis, which bounds $W(s)$ in $D$, so exactly one of the two sectors lies in $W(s)$, namely the one containing the inner descending line. Each sector is connected, so the sector in $W(s)$ lies in $\Lambda^{(N)}_s$. The other sector lies outside $W(s)$, and hence in a different component, since $H\ge h_N$ on $\partial W(s)$.

\begin{dfn}\label{def:lobe}
The \emph{lobe} of $s$ is $\Lambda_s=\Lambda^{(N)}_s$. Equivalently, $\Lambda_s$ is the component of $\{H<h_N\}\cap\mathcal{S}_3$ which contains the sector of $\{H<h_N\}$ at $s$ lying in $W(s)$, that is, the component which touches $s$ from inside its wake.
\end{dfn}

The next lemma shows that the components $\Lambda^{(n)}_q$, together with one more, are all the components, and that $A(\Lambda)$ consists of the angles of the parameter rays meeting $\Lambda$. In particular, the lobe angles of a saddle, which were defined combinatorially in Section~\ref{subsec:leaf}, are exactly the angles visible from its lobe. This makes each component a visible region of the parameter plane, in which we can use the puzzles of~\cite{BH2}.

\begin{lmm}\label{lem:lobe}
Let $n\ge1$.
\begin{enumerate}\renewcommand{\theenumi}{\alph{enumi}}\renewcommand{\labelenumi}{\textup{(\theenumi)}}
\item For every saddle $q$ of depth $\le n$, the component $\Lambda^{(n)}_q$ is in the wake case with $q(\Lambda^{(n)}_q)=q$, and it is the only such component. Exactly one component $\Lambda^{(n)}_\emptyset$ is in the exterior case.
\item For every component $\Lambda$ of $\{H<h_n\}\cap\mathcal{S}_3$, the angles of the parameter rays meeting $\Lambda$ are exactly those of $\mathrm{int}\,A(\Lambda)$.
\item In the wake case, each component arc of $A(\Lambda)$ has closure ${[i/3^n,(i+1)/3^n]}$ for some ${i\in\mathbb{Z}}$. In both cases $(\theta_\Lambda,\theta_\Lambda+3^{-n})\subseteq\mathrm{int}\,A(\Lambda)$.
\end{enumerate}
\end{lmm}

\begin{proof}
The proof rests on the behaviour of the parameter angle along a level curve just below $h_n$, which we describe first. Let $\Lambda$ be a component of $\{H<h_n\}\cap\mathcal{S}_3$, and put $\beta^\varepsilon_\Lambda=\Lambda\cap\{H=h_n-\varepsilon\}$ for a small $\varepsilon>0$. The collar of $\Lambda$ is mapped conformally onto the annulus $B_n(\mathcal{P})$, which contains no critical point of $h_{\mathcal{P}}$, and $h_{\mathcal{P}}$ is constant on each boundary component of $B_n(\mathcal{P})$. Hence the level curves of $h_{\mathcal{P}}$ in $B_n(\mathcal{P})$ are simple closed curves which meet each gradient line exactly once, and so $\beta^\varepsilon_\Lambda$ is a simple closed curve which meets each parameter ray meeting $\Lambda$ exactly once. We orient it so that $\{H<h_n-\varepsilon\}\cap\Lambda$ lies on its left. By Lemma~\ref{lem:rays}(a), $\alpha$ increases strictly along $\beta^\varepsilon_\Lambda$ at its points on parameter rays. As explained previously, every other point of $\beta^\varepsilon_\Lambda$ lies on a descending gradient line from a saddle. This saddle lies above the level $h_n-\varepsilon$, and since $\varepsilon$ is small, it has depth at most $n$. There are only finitely many such saddles, each with two descending lines, and each line meets $\beta^\varepsilon_\Lambda$ at most once, since $H$ decreases strictly along it. At such a point, let $q'$ be the first saddle met by ascending. Then, by Lemma~\ref{lem:rays}(c) and the discussion following it, the angle jumps across $\Pi_1(q')$, forward if the line is the outer line of $q'$, and backward if it is the inner line. In the latter case $\Lambda$ meets $W(q')$, and hence $\Lambda\subseteq W(q')$.

We next show one direction of (b) by showing that every parameter ray meeting $\Lambda$ has its angle in $\mathrm{int}\,A(\Lambda)$. Such a ray runs from a point of $\Lambda$ up into the region $\{H>h_1\}$, and it cannot cross the curves $\partial W(r)$ for the saddles $r$ of depth $\le n$, on which $H\ge h_n$. In the wake case, $\Lambda$ lies in $W(q)$, and it lies outside the wakes of the saddles $u$ in the definition of $A(\Lambda)$, since such a wake containing $\Lambda$ would be smaller than $W(q)$. In the exterior case, $\Lambda$ lies outside the wakes of all these saddles $u$. The ray stays on the same side of each of these wakes until it passes the level $h_1$. Above the level $h_1$, where $\alpha$ is a coordinate on the level circles by Lemma~\ref{lem:rays}(b), the wake of a saddle $r$ consists of the parameters with angles in $\Pi_1(r)$. Hence the angle of the ray lies in $A(\Lambda)$. It is not an end point of $A(\Lambda)$. Indeed, the end points are landing angles of saddles of depth at most $n$, and the rays of these angles end at those saddles, at heights at least $h_n$, without entering $\{H<h_n\}$.

We now prove (c), which only concerns angles. An angle of level $\le n$ is a landing angle of a saddle $u'$ of depth $\le n$. In the wake case, if such an angle lies in $\mathrm{int}\,\Pi_1(q)$, then $\Pi_1(u')\subseteq\Pi_1(q)$, since wakes are nested or disjoint, so that $\Pi_1(u')$ lies in one of the intervals $\Pi_1(u)$. In the exterior case, $\Pi_1(u')$ also lies in one of the intervals $\Pi_1(u)$, by maximality. So the interior of an arc of $A(\Lambda)$ contains no angle of level $\le n$. In the wake case it does not contain $0$ either, since $A(\Lambda)\subseteq\Pi_1(q)$, and its end points, which are landing angles of saddles of depth at most $n$, lie in $3^{-n}\mathbb{Z}$. The arc has positive length, since distinct saddles have distinct landing angles, so that two of the intervals $\Pi_1(u)$, or one of them and $\Pi_1(q)$, never share an end point. An arc of positive length whose end points lie in $3^{-n}\mathbb{Z}$, and whose interior meets $3^{-n}\mathbb{Z}$ at no point, has closure ${[i/3^n,(i+1)/3^n]}$ for some $i$. Finally, $(\theta_\Lambda,\theta_\Lambda+3^{-n})$ contains no angle of level $\le n$, and in the exterior case no interval $\Pi_1(u)$ contains $\theta_\Lambda=0$. So no interval $\Pi_1(u)$ meets $(\theta_\Lambda,\theta_\Lambda+3^{-n})$, and since $\theta_\Lambda$ is the smallest angle of $A(\Lambda)$, we obtain $(\theta_\Lambda,\theta_\Lambda+3^{-n})\subseteq\mathrm{int}\,A(\Lambda)$.

For (a), suppose first that $\Lambda$ is in the wake case. The angles along $\beta^\varepsilon_\Lambda$ lie in $\Pi_1(q)$, an interval of length less than $1$. We may therefore regard the angle as a real-valued function on $\beta^\varepsilon_\Lambda$ minus the finitely many points where it jumps, with values in a fixed lift of $\Pi_1(q)$, and its total change over one turn is $0$. Since it increases along the arcs, some jump is backward, at the inner line of a saddle $q'$ of depth $\le n$ with $\Lambda\subseteq W(q')$. The angles on either side of this jump lie just inside $\Pi_1(q')$, near its two end points, and they also lie in $\Pi_1(q)$. As the wakes of $q$ and $q'$ both contain $\Lambda$, they are nested. If $W(q)$ were strictly smaller than $W(q')$, then $\Pi_1(q)$ would lie in $\mathrm{int}\,\Pi_1(q')$ and could not contain angles near the end points of $\Pi_1(q')$. So $\Pi_1(q')\subseteq\Pi_1(q)$, and $q'=q$ by the minimality of $q$. Thus the inner descending line of $q$ meets $\Lambda$. Its part below $h_n$ is connected and lies in $\{H<h_n\}$, so it lies in $\Lambda$, and $\Lambda=\Lambda^{(n)}_q$. Conversely, $\Lambda^{(n)}_q$ lies in $W(q)$, and it contains parameters near the inner descending line of $q$, whose angles are just above $\theta^-_q$ or just below $\theta^+_q$ by Lemma~\ref{lem:rays}(c). These angles lie in no interval $\Pi_1(r)\subsetneq\Pi_1(q)$, since distinct saddles have distinct landing angles. So $\Lambda^{(n)}_q$ lies in no smaller wake, and $q(\Lambda^{(n)}_q)=q$.

Suppose next that $\Lambda$ is in the exterior case. Then no jump along $\beta^\varepsilon_\Lambda$ is backward, so the lifted angle increases over one turn by an integer $m\ge1$. Each jump is across an interval $\Pi_1(q')$ with $\Lambda$ outside $W(q')$, and this interval lies in one of the maximal intervals $\Pi_1(u)$. So the jumps skip no angle of $\mathrm{int}\,A(\Lambda)$, and as the lifted angle increases by $m$, every angle of $\mathrm{int}\,A(\Lambda)$ is attained $m$ times on $\beta^\varepsilon_\Lambda$. Since a parameter ray meets $\beta^\varepsilon_\Lambda$ at most once, we get $m=1$, and the ray of every angle of $\mathrm{int}\,A(\Lambda)$ meets $\Lambda$. Since $H$ decreases along a parameter ray, the ray meets at most one component of $\{H<h_n\}$. As $\mathrm{int}\,A(\Lambda)$ is the same for all components in the exterior case, and contains $0$ by (c), there is at most one such component. There is one, since $R(0)$ lies in no wake and, as $0$ has no level, it does not end at a saddle and so reaches $\{H<h_n\}$.

To complete the proof of (b), let $\alpha\in\mathrm{int}\,A(\Lambda)$. In the exterior case we have seen that $R(\alpha)$ meets $\Lambda$. In the wake case, $R(\alpha)$ lies in $W(q)$ and outside the wakes of the saddles $u$, since this holds above the level $h_1$ and the ray cannot cross the boundaries of these wakes. It does not end at a saddle of depth $\le n$, since $\alpha$ has no level $\le n$ by the proof of (c). So it reaches $\{H<h_n\}$, in a component $\Lambda'$ say, which lies in $W(q)$ and outside the wakes of the saddles $u$. Every wake of a saddle of depth $\le n$ strictly inside $W(q)$ lies in the wake of some $u$, so $q(\Lambda')=q$, and $\Lambda'=\Lambda$ by (a).
\end{proof}

\subsection{Base points and basic loops}\label{subsec:basicloops}

We now fix the base points which we use in the rest of the paper. Let $\Lambda$ be a component of $\{H<h_n\}\cap\mathcal{S}_3$, and let $0<\delta<3^{-n}$ be small, with $\theta_\Lambda+\delta$ not preperiodic. The angle $\theta_\Lambda+\delta$ lies in $\mathrm{int}\,A(\Lambda)$, and so the ray $R(\theta_\Lambda+\delta)$ meets $\Lambda$. Since $H$ decreases along the ray, it passes through the collar of $\Lambda$. Let $\lambda_0=\lambda_0(\Lambda)$ be a point of the collar on this ray. Its parameter angle is $\theta_\Lambda+\delta$, so the natural coding at $\lambda_0$ is $I_{\theta_\Lambda+\delta}$. At $\lambda_0$, a dynamical ray which crashes has an angle which is a preimage of $1/3$ or $2/3$, and so strictly preperiodic, or a preimage of $\theta_\Lambda+\delta$, and so not preperiodic. Hence no dynamical ray of a periodic angle crashes at $\lambda_0$, a fact which will be used in the proof of Theorem~\ref{thm:codes}. By Lemma~\ref{lem:switch}, the coding $I_{\theta_\Lambda+\delta}$ agrees with $I_{\theta_\Lambda}$ on the first $n$ letters of all angles outside a set that shrinks to finitely many points as $\delta\to0$.

Let $\mathcal{P}$ be the pattern of $\Lambda$, and let $\ell=\Lambda\cap\{H=H(\lambda_0)\}$ be the level curve through its base point $\lambda_0$. By the description of the collar, $\ell$ is a simple closed curve, and $\lambda\mapsto\Phi_\lambda(v_2)$ maps it once around a closed level curve $L$ of $h_{\mathcal{P}}$ in the annulus $B_n(\mathcal{P})$. Since $\ell$ lies in the collar, the pattern is constant along it, and for this reason we shall go around $\ell$ rather than the boundary of $\Lambda$ when we compute monodromies. Let $\beta$ be the boundary of $\Lambda$ in $\{H=h_n\}$, based on $R(\theta_\Lambda+\delta)$ and oriented by increasing parameter angle. We write $\beta_s$ for the boundary of the lobe $\Lambda_s$, and $\beta^{(n)}_q$ for that of $\Lambda^{(n)}_q$, where $q$ is a saddle of depth $\le n$ or $q=\emptyset$.

The next lemma shows that these curves are basic loops, that the rooted ones are the loops $\beta_s$, so that every saddle has its own basic loop, and that every basic loop arises in this way. It also justifies going around $\ell$ instead of $\beta$.

\begin{lmm}\label{lem:basicloop}
Let $\Lambda$ be a component of $\{H<h_n\}\cap\mathcal{S}_3$, and let $\beta$ be its boundary in $\{H=h_n\}$. Then $\beta$ is a basic loop, and it is homotopic to $\ell$ in $\mathrm{BH}_\zeta\cap\mathcal{S}_3$, by a homotopy moving the base point along $R(\theta_\Lambda+\delta)$. It has a root if and only if $\Lambda=\Lambda_s$ for a saddle $s$ of depth $n$, and then its root is $s$. Conversely, every basic loop in $\{H=h_n\}$ is the boundary of exactly one component of $\{H<h_n\}\cap\mathcal{S}_3$.
\end{lmm}

\begin{figure}[t]
\centering
\begin{tikzpicture}[line width=0.7pt,>=Stealth,font=\small,scale=1.05]
\draw[gray] (-3.9,5.6) -- (3.9,5.6);
\draw[line width=1.6pt] (-3.45,5.6) -- (0,0) -- (3.45,5.6);
\draw[thick] (-1.1,5.6) -- (0,4) -- (1.1,5.6);
\draw (-0.33,5.6) -- (0,5.05) -- (0.33,5.6);
\node at (-3.45,6.05) {$\tfrac{17}{27}$}; \node at (3.45,6.05) {$\tfrac{10}{27}$};
\node at (-1.1,6.05) {$\tfrac{16}{27}$}; \node at (1.1,6.05) {$\tfrac{11}{27}$};
% the lobe of t, in the other sector at t
\filldraw[fill=gray!12,draw=black,thin] (0,4) .. controls (-0.12,4.25) and (-0.42,4.65) .. (0,4.8) .. controls (0.42,4.65) and (0.12,4.25) .. (0,4);
\node[font=\footnotesize] at (0.62,4.55) {$\Lambda_t$};
% the lobe of s and its boundary beta_s
\filldraw[fill=gray!25,draw=black,line width=1.6pt,postaction={decorate},decoration={markings,mark=at position 0.3 with {\arrow{<}},mark=at position 0.7 with {\arrow{<}}}] (0,0) .. controls (-0.55,1.3) and (-2.0,2.9) .. (0,4) .. controls (2.0,2.9) and (0.55,1.3) .. (0,0);
% the level curve ell through the base point
\draw[thick,name path=ell] (0,1.0) .. controls (0.45,1.55) and (1.25,2.6) .. (0,3.2) .. controls (-1.25,2.6) and (-0.45,1.55) .. (0,1.0);
% moving ell up the gradient lines of H onto beta_s
\foreach \y/\a/\b in {2.4/0.72/0.96, 2.9/0.49/0.93}
  {\draw[gray,->] (\a,\y) -- (\b,\y); \draw[gray,->] (-\a,\y) -- (-\b,\y);}
\draw[gray,->] (-0.54,1.7) -- (-0.79,1.7);
\draw[thick,dashed] (0,0) -- (0,1.0);
\draw[thick,dashed] (0,4) -- (0,3.2);
% the parameter ray R(theta^-_s + delta) and the base point
\path[name path=ray] (3.1,5.6) .. controls (2.3,4.2) and (1.2,2.4) .. (0.2,1.3);
\path[name intersections={of=ray and ell,by=L0}];
\draw[->] (3.1,5.6) .. controls (2.3,4.2) and (1.2,2.4) .. (L0);
\fill (L0) circle (1.8pt);
\node at ($(L0)+(-0.33,-0.02)$) {$\lambda_0$};
\node[rotate=58,font=\footnotesize] at (1.75,3.75) {$R(\theta^-_s+\delta)$};
\fill (0,0) circle (2pt) node[below] {$s$};
\fill (0,4) circle (2pt) node[left=2pt] {$t$};
\fill (0,5.05) circle (1.6pt) node[right] {$u$};
\node at (0,2.3) {$\ell$};
\node (bl) at (-1.75,3.75) {$\beta_s$}; \draw[thin] (bl) -- (-0.85,3.25);
\node (lam) at (-1.6,1.1) {$\Lambda_s$}; \draw[thin] (lam) -- (-0.38,1.2);
\end{tikzpicture}
\caption{The basic loop $\beta_s$ bounding the lobe of $s=\{\frac{10}{27},\frac{17}{27}\}$. It passes through $s$ and $t=\{\frac{11}{27},\frac{16}{27}\}$, and its root is $s$. The ascending gradient lines of $H$ (grey arrows) carry $\ell$ onto $\beta_s$, and the points reaching $s$ and $t$ lie on their descending lines into $\Lambda_s$ (dashed).}\label{fig:basicloop}
\end{figure}
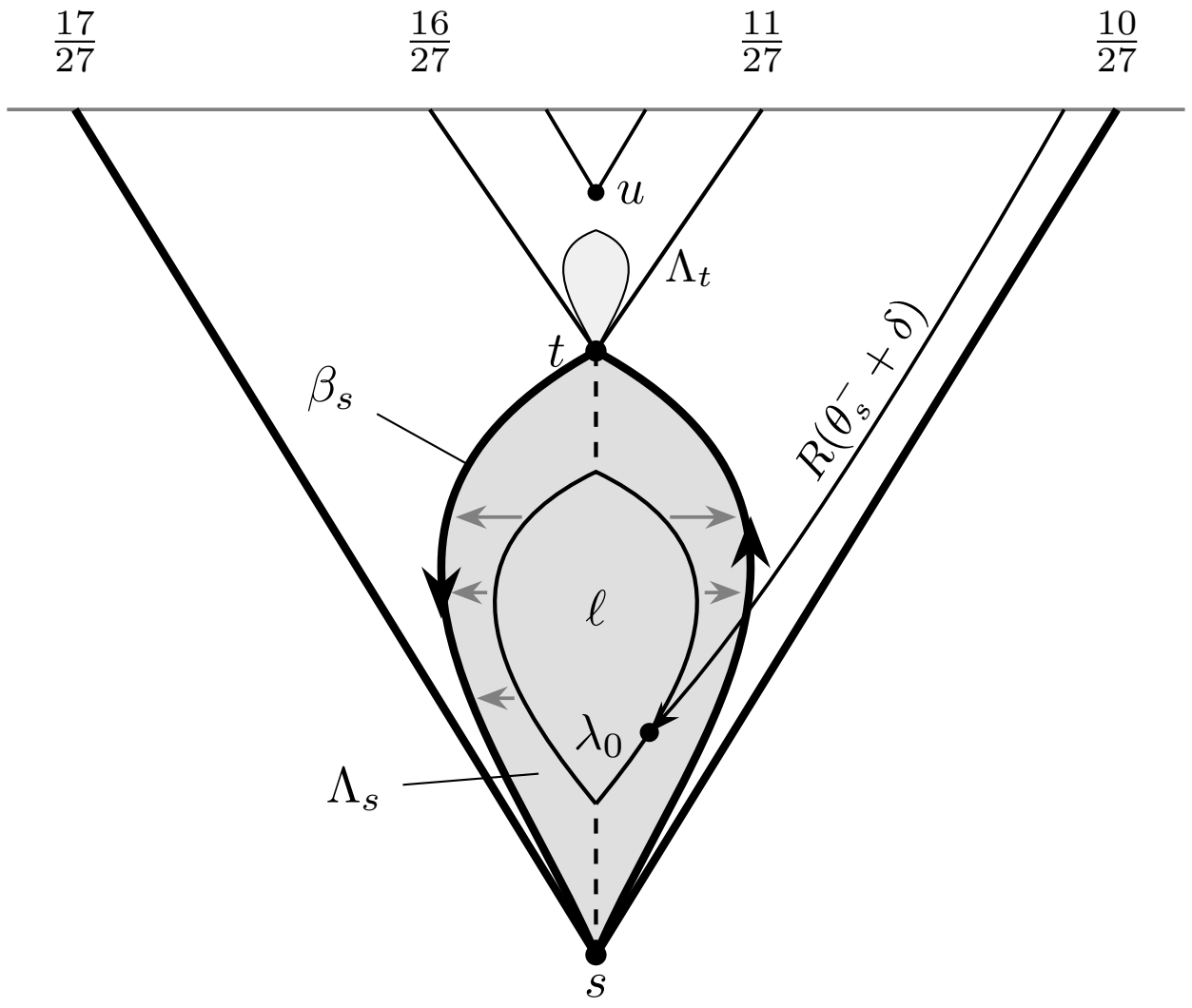

\begin{proof}
Let $r$ be a saddle on $\beta$. Since $H(r)=h_n$, it has depth $n$, so $\Lambda$ lies inside or outside $W(r)$. On the other hand, in the coordinate of Lemma~\ref{lem:rays}(c), the set $\{H<h_n\}$ consists near $r$ of two sectors, each containing one descending line of $r$, and these lie on different sides of $\partial W(r)$. So $\Lambda$ occupies only one of these sectors.

We now move each point of $\ell$ up the ascending gradient line of $H$ through it to the level $h_n$ (see Figure~\ref{fig:basicloop}). The collar contains no saddle, so each such line reaches the level $h_n$, either at a point of $\beta$ which is not a saddle, or at a saddle on $\beta$. The resulting map from $\ell$ onto $\beta$ is continuous, also at the points of $\ell$ whose line ends at a saddle, by the local picture of Lemma~\ref{lem:rays}(c). It is injective, since the ascending lines through two distinct points of $\ell$ could only end at the same point at a saddle $r$ on $\beta$. Hence $\beta$ is a simple closed curve in $\{H=h_n\}$, that is, a basic loop. Reversing this motion, we move each point $p$ of $\beta$ down the descending gradient line of $H$ from $p$ to the level $H(\lambda_0)$, using, at a saddle, the descending line into $\Lambda$. This is continuous, also at the saddles. This gives the homotopy, under which the base point moves down $R(\theta_\Lambda+\delta)$.

Suppose that $\beta$ has a root $r$. Then $r$ is a saddle of depth $n$ on $\beta$, and $\gamma_r$ surrounds $\beta$, so $\Lambda\subseteq W(r)$ and $\Lambda$ occupies the sector at $r$ in $W(r)$. A wake strictly inside $W(r)$ contains no parameters near $r$, since $r$ does not lie in its closure. So $q(\Lambda)=r$, and $\Lambda=\Lambda^{(n)}_r=\Lambda_r$ by Lemma~\ref{lem:lobe}(a). Conversely, the lobe $\Lambda_s$ of a saddle $s$ of depth $n$ touches $s$, so $s$ lies on $\beta_s$, and $\gamma_s$ surrounds $\beta_s$ since $\Lambda_s\subseteq W(s)$.

For the last claim, let us take a simple loop in $\{H=h_n\}$. By the maximum principle, it bounds a disc on which $H<h_n$. The parameters just inside the loop lie in one component $\Lambda$ of $\{H<h_n\}\cap\mathcal{S}_3$, and no other component lies inside, since such a component would be a bounded domain on whose boundary the harmonic function $H>0$ vanishes. Hence the loop is the boundary of $\Lambda$ in $\{H=h_n\}$, and of no other component.
\end{proof}

\section{Return times}\label{sec:return}

As in the quadratic case, return times will characterise when codings of angles change, allowing us to describe the monodromy. In~\cite{IR1}, the periods of conspicuous hyperbolic components give the return times. In the cubic setting, each saddle has its own return times, defined through the periodic angles among its lobe angles.

Let $s$ be a saddle of depth $N$, with kneading sequence $K(s)=k_0\cdots k_{N-1}$ and lobe angles $A(\Lambda_s)$. 

\begin{dfn}\label{def:return}
Let $\Lambda$ be a component of $\{H<h_n\}\cap\mathcal{S}_3$, and let $K(\Lambda)=k_0\cdots k_{n-1}$ be the first $n$ letters of $I^+_{\theta_\Lambda}(\theta_\Lambda)$. An integer $m$ with $1\le m\le n$ is a \emph{return time} of $\Lambda$ if $k_{m-1}\ne0$ and $A(\Lambda)$ contains an angle $\theta$ with $\sigma^m(\theta)=\theta$. The return times of a saddle $s$ are those of its lobe $\Lambda_s$.
\end{dfn}

We write $\mathfrak{R}(\Lambda)$ for the set of return times of $\Lambda$, and $\mathcal{K}(\Lambda)$ for the set of $2^{|\mathfrak{R}(\Lambda)|}$ words obtained from $K(\Lambda)$ by replacing, independently for each $m\in\mathfrak{R}(\Lambda)$, the letter $k_{m-1}$ by $1$ or by $2$. For a saddle $s$ we have $\theta_{\Lambda_s}=\theta^-_s$ and $K(\Lambda_s)=K(s)$, and we write $\mathfrak{R}(s)=\mathfrak{R}(\Lambda_s)$ and $\mathcal{K}(s)=\mathcal{K}(\Lambda_s)$. In the notation of~\cite{D}, $\mathcal{K}(s)$ is $K(s)$ with $\bar0$ written at the return times.

Since, by Lemma~\ref{lem:lobearcs}, $A(\Lambda_s)$ is a finite union of intervals $[i/3^N,(i+1)/3^N]$ and the angles fixed by $\sigma^n$ are the fractions $m/(3^n-1)$, $\mathfrak{R}(s)$ is determined by a finite computation. The condition $k_{n-1}\ne0$ cannot be dropped. For $s_3=\{4/9,5/9\}$, with $K(s_3)=\mathtt{00}$, the lobe $[4/9,5/9]$ contains the fixed angle $1/2$, but $\mathfrak{R}(s_3)=\emptyset$, and the coding of its lobe all begin with $\mathtt{00}$.

By Lemma~\ref{lem:switch}, the partitions at all angles $\alpha\in\Pi_1(s)$ coincide outside the set $\mathbb{T}_\star=\mathbb{T}_{\star_1}\cup\mathbb{T}_{\star_2}$ of $s$, and on $\mathbb{T}_\star$ the partitions at $\theta^-_s$ and $\theta^+_s$ take opposite letters. As in \cite{IR1}, we therefore treat $\mathbb{T}_\star$ as a piece of the partition with its own letter $\star$, and call it the \emph{$\star$ piece}. By Lemma~\ref{lem:switch}, the entries with the letter $\star$ are exactly those at which the codings at $\theta^-_s$ and $\theta^+_s$ differ.

\begin{dfn}\label{def:fourletter}
Let $I^{\star}_s:\mathbb{T}\to\{0,1,2,\star\}^{\mathbb{N}}$ be the itinerary map whose $j$-th letter is $\star$ if $\sigma^j(\theta)\in\mathbb{T}_\star$, and is the letter of $\sigma^j(\theta)$ in the partition at $\theta^-_s$ otherwise. 
\end{dfn}

For a word $w$ over $\{0,1,2,\star\}$, let $\mathbb{T}^\star_w$ be the set of angles $\theta$ such that $I^{\star}_s(\theta)$ begins with $w$. Then $I^{\star}_s(\theta)$ has the letter $\star$ at position $j$ if and only if $\sigma^j(\theta)\notin\mathbb{T}_0$ and $\sigma^{j+1}(\theta)\in\Pi_1(s)$. The itineraries $I_{\theta^-_s}(\theta)$ and $I_{\theta^+_s}(\theta)$ are obtained from $I^{\star}_s(\theta)$ by replacing each $\star$ by $1$ or $2$, in opposite ways. The cut points of the codings $I_{\theta^-_s}$, $I_{\theta^+_s}$ and $I^{\star}_s$, namely $1/3$, $2/3$, $\theta^{\pm}_s/3$ and $\theta^{\pm}_s/3+2/3$, lie in $\Xi$, and so do all their preimages, since $\sigma^{-1}(\Xi)=\Xi$. Hence, for $\theta\notin\Xi$, the three itineraries of $\theta$ are defined and no point of the orbit of $\theta$ is a cut point.

Recall also that the $\star$ piece consists of the two closed arcs $\mathbb{T}_{\star_1}=[\theta^-_s/3,\theta^+_s/3]$ and $\mathbb{T}_{\star_2}=[\theta^-_s/3+2/3,\theta^+_s/3+2/3]$, each of which is mapped by $\sigma$ bijectively onto $\Pi_1(s)$. So if the orbit of an angle $\eta$ enters the $\star$ piece at time $n-1$, it returns to $\Pi_1(s)$ at time $n$. We now describe the angles near $\eta$ which do the same.

\begin{dfn}\label{def:returnint}
Let $\eta\in\mathbb{T}\setminus\Xi$ and $n\ge1$ be such that $\sigma^{n-1}(\eta)$ lies in the $\star$ piece, and let $b$ be the arc of the $\star$ piece, $\mathbb{T}_{\star_1}$ or $\mathbb{T}_{\star_2}$, which contains $\sigma^{n-1}(\eta)$. The \emph{return interval} $R_n(\eta)$ is the connected component of $\sigma^{-(n-1)}(\mathrm{int}\,b)$ containing $\eta$.
\end{dfn}

Return intervals have the following properties.

\begin{lmm}\label{lem:returnint}
Let $R_n(\eta)$ be a return interval. Then $\sigma^n$ maps $R_n(\eta)$ affinely and bijectively onto $\mathrm{int}\,\Pi_1(s)$. Moreover, the following hold.
\begin{enumerate}\renewcommand{\theenumi}{\alph{enumi}}\renewcommand{\labelenumi}{\textup{(\theenumi)}}
\item Either $R_n(\eta)\subseteq \mathrm{int}\,\Pi_1(s)$ or $R_n(\eta)\cap \mathrm{int}\,\Pi_1(s)=\emptyset$.
\item The first $n$ letters of $I^{\star}_s$, and hence of $I_{\theta^-_s}$, are constant on $R_n(\eta)$.
\item If $R_n(\eta)\subseteq \mathrm{int}\,\Pi_1(s)$, then $R_n(\eta)$ contains exactly one angle fixed by $\sigma^n$.
\end{enumerate}
\end{lmm}

\begin{proof}
We write $R_n=R_n(\eta)$. Throughout, we use the fact that $\sigma^m(\theta^{\pm}_s)\notin\Pi_1(s)$ for every $m\ge1$. Indeed, for $m\le N-1$ this follows from Lemma~\ref{lem:minor}, together with $\sigma^m(\theta^{\pm}_s)\ne\theta^{\pm}_s$, which holds because the levels differ. For $m\ge N$ we have $\sigma^m(\theta^{\pm}_s)=0\notin\Pi_1(s)$.

Since $\mathrm{int}\, b$ is a proper open arc, $\sigma^{n-1}$ maps $R_n$ affinely and bijectively onto $\mathrm{int}\, b$. Moreover, the $\star$ piece lies in $(0,1/3)\cup(2/3,1)$, and $\sigma$ maps each of its two arcs bijectively onto $\Pi_1(s)$. 

For (a), suppose that $R_n$ meets $\mathrm{int}\,\Pi_1(s)$ without being contained in it. Since $R_n$ is connected, it then contains $\theta^+_s$ or $\theta^-_s$, and hence $\sigma^n(\theta^{\pm}_s)\in \mathrm{int}\,\Pi_1(s)$, a contradiction.

For (b), note first that the letter at position $n-1$ is $\star$ on $R_n$. Suppose that the letter at some position $i\le n-2$ were not constant. Then $\sigma^i(x)$ would be one of the cut points $1/3$, $2/3$, $\theta^{\pm}_s/3$, $\theta^{\pm}_s/3+2/3$ of the four-letter coding for some $x\in R_n$. If $\sigma^i(x)\in\{1/3,2/3\}$, then $\sigma^{n-1}(x)=0$, which does not lie in $b$. Otherwise $\sigma^{i+1}(x)=\theta^{\pm}_s$, and so $\sigma^n(x)=\sigma^{n-1-i}(\theta^{\pm}_s)\notin\Pi_1(s)$, although $\sigma^n(x)\in \mathrm{int}\,\Pi_1(s)$. Hence the first $n$ letters of $I^{\star}_s$ are constant on $R_n$. At a position with the letter $\star$, the image $\sigma^i(R_n)$ is a connected subset of the $\star$ piece, so it lies in $\mathbb{T}_{\star_1}\subseteq\mathbb{T}_1(\theta^-_s)$ or in $\mathbb{T}_{\star_2}\subseteq\mathbb{T}_2(\theta^-_s)$, and the letter of $I_{\theta^-_s}$ is constant there as well.

For (c), suppose that $R_n\subseteq\mathrm{int}\,\Pi_1(s)$. The inverse of $\sigma^n|_{R_n}$ then extends to a map from $\Pi_1(s)$ onto $\overline{R_n}\subseteq\Pi_1(s)$ which contracts by the factor $3^{-n}$, so it has exactly one fixed point. This point is not an end point of $R_n$, since $\sigma^n$ maps the end points to $\theta^{\pm}_s$, which are not periodic.
\end{proof}

We can now describe the codes of the lobe angles of $s$ in terms of its kneading sequence and its return times. The following theorem is the core of the paper.

\begin{thm}\label{thm:codes}
Let $\Lambda$ be a component of $\{H<h_n\}\cap\mathcal{S}_3$, where $n\ge1$.
\begin{enumerate}\renewcommand{\theenumi}{\alph{enumi}}\renewcommand{\labelenumi}{\textup{(\theenumi)}}
\item An angle $\theta\notin\Xi$ lies in $A(\Lambda)$ if and only if the first $n$ letters of $I_{\theta_\Lambda}(\theta)$ form a word of $\mathcal{K}(\Lambda)$.
\item If $m\in\mathfrak{R}(\Lambda)$ and $v,w\in\mathcal{K}(\Lambda)$, then the first $n$ letters of $v_0\cdots v_{m-1}w$ form a word of $\mathcal{K}(\Lambda)$.
\end{enumerate}
\end{thm}

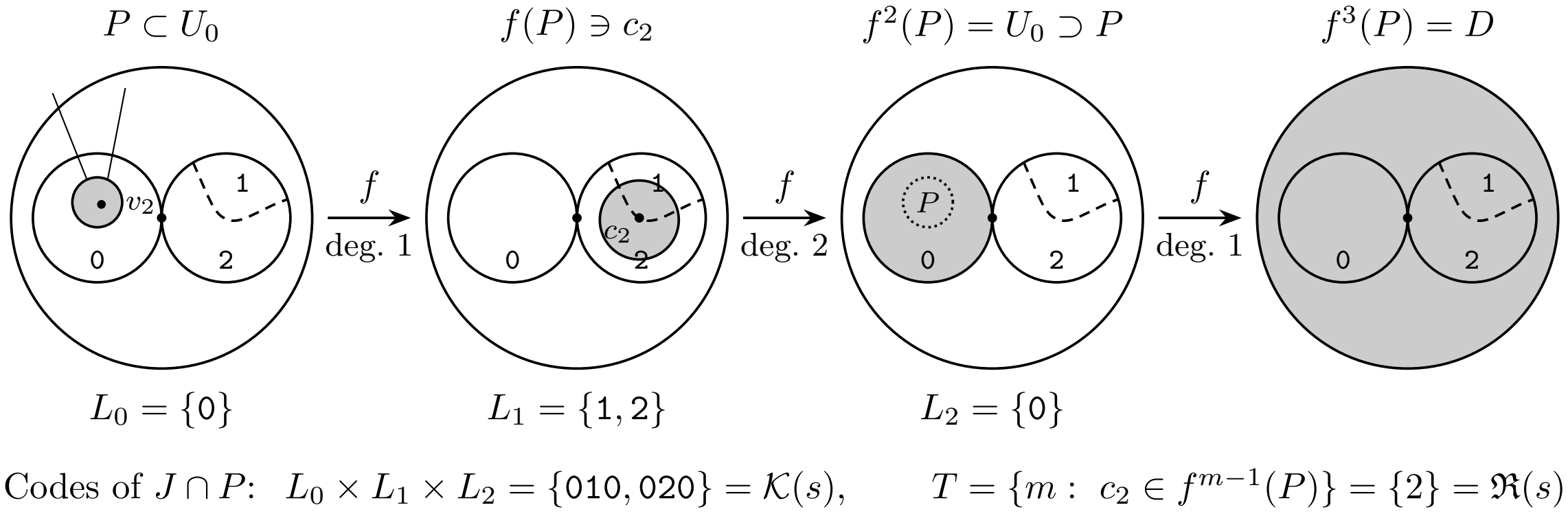
\begin{figure}[t]
\centering
\begin{tikzpicture}[line width=0.7pt,>=Stealth,font=\small]
% one depth-0 picture: D = {G<3G_1} (circle), U_0 and U_1 meeting at c_1, and the cut through c_2 in U_1
\newcommand{\depthzero}[1]{%
  \begin{scope}[xshift=#1]
  \draw (0,0) circle (1.45);
  \draw (-0.62,0) circle (0.62) (0.62,0) circle (0.62);
  \fill (0,0) circle (1.3pt);
  \draw[densely dashed] (0.3,0.54) .. controls (0.45,0.2) and (0.5,0.05) .. (0.6,0.0) .. controls (0.75,-0.1) and (0.95,0.1) .. (1.22,0.18);
  \node[font=\scriptsize] at (0.78,0.34) {$\mathtt{1}$}; \node[font=\scriptsize] at (0.62,-0.4) {$\mathtt{2}$};
  \node[font=\scriptsize] at (-0.62,-0.4) {$\mathtt{0}$};
  \end{scope}}
% panel 0: P, of depth 2, in U_0, and two rays entering it
\fill[gray!40] (-0.62,0.15) circle (0.24);
\depthzero{0cm}
\draw (-0.62,0.15) circle (0.24);
\fill (-0.58,0.13) circle (1.2pt);
\node[font=\scriptsize] at (-0.2,0.12) {$v_2$};
\draw[thin] (-1.05,1.2) -- (-0.72,0.37) (-0.35,1.25) -- (-0.52,0.37);
\node at (0,1.85) {$P\subset U_0$};
% panel 1: f(P), of depth 1, contains c_2
\fill[gray!40] (4+0.6,-0.02) circle (0.38);
\depthzero{4cm}
\draw (4+0.6,-0.02) circle (0.38);
\fill (4+0.6,0) circle (1.3pt);
\node[font=\scriptsize,anchor=north east,inner sep=1pt] at (4+0.58,-0.03) {$c_2$};
\node at (4,1.85) {$f(P)\ni c_2$};
% panel 2: f^2(P) = U_0, contains P
\fill[gray!40] (8-0.62,0) circle (0.62);
\depthzero{8cm}
\draw[densely dotted] (8-0.62,0.15) circle (0.24);
\node[font=\scriptsize] at (8-0.62,0.15) {$P$};
\node at (8,1.85) {$f^2(P)=U_0\supset P$};
% panel 3: f^3(P) = D
\fill[gray!40] (12,0) circle (1.45);
\depthzero{12cm}
\node at (12,1.85) {$f^3(P)=D$};
% the maps
\foreach \x/\d in {2/1,6/2,10/1} {\draw[->] (\x-0.4,0) -- node[above] {$f$} node[below,font=\footnotesize] {deg.\ $\d$} (\x+0.4,0);}
% the sets L_j
\node at (0,-1.85) {$L_0=\{\mathtt{0}\}$};
\node at (4,-1.85) {$L_1=\{\mathtt{1},\mathtt{2}\}$};
\node at (8,-1.85) {$L_2=\{\mathtt{0}\}$};
\node at (6,-2.6) {Codes of $J\cap P$: $\ L_0\times L_1\times L_2=\{\mathtt{010},\mathtt{020}\}=\mathcal{K}(s)$, \qquad $T=\{m:\ c_2\in f^{m-1}(P)\}=\{2\}=\mathfrak{R}(s)$};
\end{tikzpicture}
\caption{The orbit of the puzzle piece $P\ni v_2$ of depth $2$ for the lobe of $s=\{\frac{10}{27},\frac{17}{27}\}$, schematically.}\label{fig:puzzle}
\end{figure}

\begin{proof}
We use the puzzle of~\cite[Sections 2 and 3]{BH2} at the parameter $\lambda_0=\lambda_0(\Lambda)$ of Section~\ref{subsec:basicloops}, a parameter just inside $\Lambda$. The following argument is visualised in Figure~\ref{fig:puzzle}. Recall that the puzzle pieces of depth $d$ are the components of $\{G<3h_{d+1}\}$. Since $3h_1=G_1$, those of depth $0$ are the sets $U_0$ and $U_1\ni c_2$ of Section~\ref{subsec:itineraries}. Each puzzle piece is a disc, by the maximum principle, and each piece of depth $d$ lies in a piece of depth $d-1$. A ray which enters a piece stays in it, since $G$ decreases along rays. Since $G\circ f=3G$, the map $f$ sends each piece of depth $d$ properly onto a piece of depth $d-1$, with degree $2$ if the piece contains $c_2$ and degree $1$ otherwise. A piece not containing $c_2$ lies on one side of each cut, so its points share a letter. A piece containing $c_2$, on the other hand, is divided by the cut through $c_2$ into two halves with the letters $1$ and $2$, each of which is mapped homeomorphically onto the image piece minus the image of the cut. Let $P$ be the piece of depth $n-1$ containing $v_2$. Its top annulus $P\cap\{G>3h_{n+1}\}$ is $\Phi_{\lambda_0}^{-1}(B_n(\mathcal{P}(\lambda_0)))$. We put 
\[T=\{m:\ 1\le m\le n,\ c_2\in f^{m-1}(P)\}.\]

We first determine the rays entering $P$. These are the rays meeting its top annulus, which $\Phi_{\lambda_0}$ maps onto $B_n(\mathcal{P}(\lambda_0))$, preserving arguments. As explained in Section~\ref{subsec:parameter}, the arguments of the points of $B_n(\mathcal{P}(\lambda_0))$ are the parameter angles of the collar of $\Lambda$, through which every parameter ray meeting $\Lambda$ passes. By Lemma~\ref{lem:lobe}(b), these angles are exactly those of $\mathrm{int}\,A(\Lambda)$.

Next we describe the codes of the points of $J\cap P$ in the natural coding at $\lambda_0$. For $0\le j\le n-1$, let $L_j=\{1,2\}$ if $c_2\in f^{j}(P)$, that is, if $j+1\in T$, and otherwise let $L_j$ consist of the common letter of the points of $f^{j}(P)$. We claim that, for $0\le j\le n$, a point $z\in J$ lies in $f^{j}(P)$ if and only if its first $n-j$ letters lie in $L_j\times\cdots\times L_{n-1}$. For $j=n$ this holds, since $f^{n}(P)=\{G<3G_1\}$ contains $J$. Suppose that it holds for $j+1$. If $c_2\in f^{j}(P)$, then $f^{j}(P)$ is the preimage of $f^{j+1}(P)$ in $U_1$, since $f$ maps $f^{j}(P)$ properly onto $f^{j+1}(P)$ with degree $2$. Otherwise $f^{j}(P)$ lies in $U_0$ or in one of the two halves of $U_1$, on which $f$ is injective, and it is the preimage of $f^{j+1}(P)$ there. In both cases $z\in f^{j}(P)$ if and only if the first letter of $z$ lies in $L_j$ and $f(z)\in f^{j+1}(P)$, which proves the claim. For $j=0$ it says that the $n$-letter codes of $J\cap P$ are exactly the words of $L_0\times\cdots\times L_{n-1}$. Since the ray of angle $\theta_\Lambda+\delta+\varepsilon$ enters $P$ and, for all small $\varepsilon>0$ outside a countable set, lands at a point whose first $n$ letters are those of $K(\Lambda)$, we have $k_j\in L_j$ for all $j$. If $m\in T$, then $v_2\in f^{m}(P)$, so the piece $f^{m}(P)$, which has smaller depth, contains $P$. Hence $f^{i+m}(P)\supseteq f^{i}(P)$, and so $L_i\subseteq L_{i+m}$ whenever $i+m\le n-1$.

We can now characterise $A(\Lambda)$ by codes. For an angle $\alpha$ and a word $w$ of length $n$, the angles whose first $n$ letters in $I_\alpha$ form $w$ make up a finite union of open arcs of total length $3^{-n}$, since $\sigma$ maps each of the three pieces of the partition at $\alpha$, of length $1/3$, injectively onto $\mathbb{T}$, up to end points. By Lemma~\ref{lem:switch}, the first $n$ letters of $I_\alpha$ and $I_{\alpha'}$ agree outside the set of angles $\theta$ with $\sigma^{j+1}(\theta)$ between $\alpha$ and $\alpha'$ for some $j<n$, which has total length at most $n|\alpha'-\alpha|$. Now fix $\delta$, and let $E_\delta$ be the set of angles whose first $n$ letters in $I_{\theta_\Lambda+\delta}$ lie in 
\[L_0\times\cdots\times L_{n-1}.\] 
All but countably many rays land, and a ray enters $P$ exactly when its landing point lies in $P$. So, by the claim and the description of the rays entering $P$, the finite unions of open arcs $E_\delta$ and $\mathrm{int}\,A(\Lambda)$ agree outside a countable set. Hence they can differ only at end points of their arcs. If two values $\delta,\delta'<3^{-n}/(2n)$ gave different products, then a word $w$ in the first product and not in the second would describe, in the two codings, two sets of length $3^{-n}$, the first in $A(\Lambda)$ and the second outside it, up to countable sets. But these two sets differ on a set of length less than $3^{-n}$, so they overlap in a set of positive length, which is impossible. Hence the product $L_0\times\cdots\times L_{n-1}$ is the same for all $\delta<3^{-n}/(2n)$. Now let $\theta\notin\Xi$. Then $\theta$ is not an end point of $A(\Lambda)$, since these lie in $\Xi$, and not a preimage of $\theta_\Lambda\in\Xi$. Moreover, for all but finitely many $\delta$, it is not an end point of an arc of $E_\delta$, since these are preimages of order $<n$ of the cut points $1/3$, $2/3$ and $(\theta_\Lambda+\delta)/3$, $(\theta_\Lambda+\delta)/3+2/3$. Taking such a small $\delta$, we see that $\theta\in A(\Lambda)$ if and only if $\theta\in E_\delta$, that is, if and only if the first $n$ letters of $I_{\theta_\Lambda}(\theta)$ lie in $L_0\times\cdots\times L_{n-1}$, by Lemma~\ref{lem:switch}.

It remains to show that $T=\mathfrak{R}(\Lambda)$. Indeed, we then have $L_0\times\cdots\times L_{n-1}=\mathcal{K}(\Lambda)$, since $L_j=\{k_j\}$ for $j+1\notin T$, so (a) follows from the previous paragraph, and (b) follows from the inclusions $L_i\subseteq L_{i+m}$: the letter of $v_0\cdots v_{m-1}w$ at a position $i<m$ lies in $L_i$, and that at a position $m\le i<n$ lies in $L_{i-m}\subseteq L_i$.

We first show that $\mathfrak{R}(\Lambda)\subseteq T$. Let $m\in\mathfrak{R}(\Lambda)$, and let $\theta\in A(\Lambda)$ with $\sigma^m(\theta)=\theta$. We claim that $v_2\in f^{m}(P)$. This is clear if $m=n$, since $f^{n}(P)=\{G<3G_1\}$, so let $m\le n-1$. As the parameter angle of $\lambda_0$ is not preperiodic, no ray in the orbit of $\theta$ crashes. The ray of angle $\theta$ enters $P$, as shown above, since the end points of $A(\Lambda)$ are strictly preperiodic, and it stays there. For $z$ on this ray at small potential, $f^{m}(z)$ lies on the same ray at the potential $3^mG(z)$, and hence still in $P$. Thus the piece $f^{m}(P)$ meets $P$, and therefore contains $P\ni v_2$. This proves the claim. Hence $f^{m-1}(P)$ contains a preimage of $v_2$, which is either $c_2$ or the co-critical point $2a$ of $c_2$, which lies in $U_0$. By the description of the codes of $J\cap P$, the points of $J\cap P$ have letters in $L_{m-1}\ni k_{m-1}\ne0$ at position $m-1$, so $f^{m-1}(P)\subseteq U_1$, and therefore $c_2\in f^{m-1}(P)$, that is, $m\in T$.

Conversely, we show that $T\subseteq\mathfrak{R}(\Lambda)$. In the exterior case, $\theta_\Lambda=0$, and all letters of $K(\Lambda)$ are $1$, since angles just above $0$ stay just above $0$, in $\mathbb{T}_1(0)$. As $0\in A(\Lambda)$ is fixed by every $\sigma^m$, we get $\mathfrak{R}(\Lambda)=\{1,\dots,n\}\supseteq T$. Suppose now that $\Lambda$ is in the wake case, with $q=q(\Lambda)$, so that $\theta_\Lambda=\theta^-_q$. Let $m\in T$, so that $L_{m-1}=\{1,2\}$ and $k_{m-1}\ne0$. Put $u=k_0\cdots k_{m-1}K(\Lambda)$. By the inclusions $L_i\subseteq L_{i+m}$, the first $n$ letters of $u$ lie in $L_0\times\cdots\times L_{n-1}$. As we saw in Section~\ref{subsec:itineraries}, the angles whose itinerary $I_{\theta^-_q}$ begins with $u$ form a nonempty union of open arcs, and we let $\eta\notin\Xi$ be one of them. Then $\eta\in A(\Lambda)$ by the characterisation of $A(\Lambda)$ above. Moreover, $I_{\theta^-_q}(\sigma^m(\eta))$ begins with $K(\Lambda)$, so that $\sigma^m(\eta)\in A(\Lambda)\subseteq\Pi_1(q)$ as well, and since $k_{m-1}\ne0$, the angle $\sigma^{m-1}(\eta)$ lies in the $\star$ piece of $q$. By Lemma~\ref{lem:returnint}, applied to $q$, the return interval $R_m(\eta)$ lies in $\mathrm{int}\,\Pi_1(q)$ and contains an angle $\theta$ with $\sigma^m(\theta)=\theta$, and $I_{\theta^-_q}(\theta)=(k_0\cdots k_{m-1})^\infty$. Applying the inclusions $L_i\subseteq L_{i+m}$ repeatedly, we see that the first $n$ letters of this itinerary lie in $L_0\times\cdots\times L_{n-1}$. Since $\theta\ne0$ is periodic, it does not lie in $\Xi$, so $\theta\in A(\Lambda)$ by the same characterisation, and $m\in\mathfrak{R}(\Lambda)$. This completes the proof.
\end{proof}

\section{Monodromy along fundamental and basic loops}\label{sec:main}

In this section we discuss the main results of the paper. Theorem~\ref{thm:main} describes the four-letter itineraries of the angles in the interval of a saddle, and Corollary~\ref{cor:monodromy} and Theorem~\ref{thm:basic} turn this into the monodromy along fundamental and basic loops. Throughout this section $s$ is a saddle of depth $N$, and $s'$ denotes a saddle conspicuous to $s$.

In the rest of this paper, we use the convention $\{m, m'\}/n\equiv \{m/n, m'/n\}$ for a pair of rational numbers, and $[m, m']/n\equiv [m/n, m'/n]$ for a closed interval.

\subsection{Main results}\label{subsec:statements}

We first define the words which describe the itineraries in $\Pi_1(s)$.

\begin{dfn}\label{def:starred}
Let $s'$ be a saddle. The \emph{discarded} kneading words of $s'$, $\widehat{\mathcal{K}}(s')$, are the words of $\mathcal{K}(s')$ cut just before the letter of a return time, that is,
\[
\widehat{\mathcal{K}}(s')=\{v_0\cdots v_{n-2}:\ v\in\mathcal{K}(s'),\ n\in\mathfrak{R}(s')\}.
\]
The \emph{starred} kneading words, $K^{\star}(s')$, are these followed by $\star$, together with $\mathcal{K}(s')$, that is, 
\[
K^{\star}(s')=\mathcal{K}(s')\cup\{p\star:\ p\in\widehat{\mathcal{K}}(s')\}.
\]
\end{dfn}

In other words, $K^{\star}(s')$ consists of the words obtained from $K(s')$ by replacing the letter at each return time by $1$, $2$ or $\star$, and cutting the word after its first $\star$. For example, for $s=\{10,17\}/27$, $K(s)=\mathtt{020}$ and $\mathfrak{R}(s)=\{2\}$, so $K^{\star}(s)=\{\mathtt{010},\mathtt{020},\mathtt{0}\star\}$.

Recall that $\Xi$ is the set of angles of the form $p/3^k$, $k\ge0$, and that the cut points of the codings $I_{\theta^-_s}$, $I_{\theta^+_s}$ and $I^{\star}_s$, and all their preimages, belong to $\Xi$ (Section~\ref{sec:return}). So for every word $w$ the set $\mathbb{T}^\star_w\setminus\Xi$ is a finite union of open arcs with end points in $\Xi$, minus $\Xi$. The main theorem describes all the four-letter itineraries in $\Pi_1(s)$, and it can be applied by a finite computation from the landing angles of the saddles conspicuous to $s$. It is the analogue of \cite[Theorem 4.1]{IR1}, but here it is an equality, apart from the set $\Xi$.

\begin{thm}\label{thm:main}
Let $s\in S$. Then
\[
\Pi_1(s)\setminus\Xi=\bigcup_{s'\triangleright s}\ \bigcup_{w\in K^{\star}(s')}\mathbb{T}^\star_w\setminus\Xi.
\]
That is, an angle $\theta\notin\Xi$ lies in $\Pi_1(s)$ if and only if $I^{\star}_s(\theta)$ begins with the kneading sequence of a saddle $s'$ conspicuous to $s$, in which the letter at each return time of $s'$ may be replaced by $1$, $2$ or $\star$, and which is cut after the first $\star$. 
\end{thm}

From this we can deduce the analogue of \cite[Corollary 4.2]{IR1}.

\begin{cor}\label{cor:monodromy}
Let $\gamma_s$ be a fundamental loop with root $s\in S$, and let $\theta\in\mathbb{T}\setminus\Xi$. Traversing $\gamma_s$ once anticlockwise maps the code $I_{\theta^+_s}(\theta)$ to $I_{\theta^-_s}(\theta)$. These two codes differ exactly at the entries where $I^{\star}_s(\theta)$ has the letter $\star$, where $1$ and $2$ are exchanged. Each exchanged entry is followed in $I_{\theta^-_s}(\theta)$ either by
\begin{enumerate}\renewcommand{\theenumi}{\alph{enumi}}\renewcommand{\labelenumi}{\textup{(\theenumi)}}
\item a finite sequence $p_1*p_2*\cdots*p_m*v$ $(m\ge0)$, or
\item an infinite sequence $p_1*p_2*\cdots$,
\end{enumerate}
where each $p_i$ is a discarded kneading word of a saddle conspicuous to $s$, $v$ is a word of $\mathcal{K}(s')$ for some $s'\triangleright s$, and each $*$ is a letter $1$ or $2$ at an entry which is again exchanged.
\end{cor}

For a basic loop $\beta$ in $\{H=h_n\}$, $n\ge1$, let $\Lambda$ be the component of $\{H<h_n\}\cap\mathcal{S}_3$ which it bounds (Lemma~\ref{lem:basicloop}). We put $A(\beta)=A(\Lambda)$, $\theta_\beta=\theta_\Lambda$, $K(\beta)=K(\Lambda)$, $\mathfrak{R}(\beta)=\mathfrak{R}(\Lambda)$ and $\mathcal{K}(\beta)=\mathcal{K}(\Lambda)$, and call the elements of $\mathfrak{R}(\beta)$ the return times of $\beta$. By Lemma~\ref{lem:lobe}(b), $A(\beta)$ is the closure of the set of parameter angles of the points of $\beta$ which lie on parameter rays, and $\theta_\beta$ is its smallest angle in $[0,1)$. For the basic loop $\beta_s$ of a saddle $s$, these data are $A(\Lambda_s)$, $\theta^-_s$, $K(s)$, $\mathfrak{R}(s)$ and $\mathcal{K}(s)$.

Blanchard, Devaney and Keen~\cite{BDK} realise automorphisms of the shift as monodromies, in particular along loops which spin the lowest critical value around its level curve. Ashley shows that the automorphisms arising from their construction generate the automorphism group of the one-sided $3$-shift~\cite{As}. Going once around a basic loop spins $v_2$ once around a level curve in this way (see the proof of Theorem~\ref{thm:basic}), and the next theorem identifies the resulting marker automorphism.

\begin{thm}\label{thm:basic}
Let $\beta$ be a basic loop in $\{H=h_n\}$, based at its point on $R(\theta_\beta+\delta)$ for a sufficiently small $\delta>0$ with $\theta_\beta+\delta$ not preperiodic, with the natural coding there.
\begin{enumerate}\renewcommand{\theenumi}{\alph{enumi}}\renewcommand{\labelenumi}{\textup{(\theenumi)}}
\item Traversing $\beta$ once anticlockwise changes the entry $x_j$ of a code $x$ if and only if $x_j\ne0$ and $\sigma^{j+1}x$ begins with a word of $\mathcal{K}(\beta)$, and then $1$ and $2$ are exchanged.
\item Suppose that $\beta$ lies in the wake of a saddle of depth $\le n$, and let $q$ be the one with the smallest wake, of depth $d$. Then $K(\beta)$ is $K(q)$ followed by $n-d$ letters $\mathtt{2}$. Moreover, $\beta$ has a root if and only if $d=n$, and then the root is $q$. If $\beta$ lies in no such wake, then $K(\beta)=\mathtt{1}\cdots\mathtt{1}$ and $\beta$ has no root.
\item The level $n$ is a return time of $\beta$ if and only if the last letter of $K(\beta)$ is not $\mathtt{0}$, that is, unless $\beta$ has a root $s$ and $K(s)$ ends with $\mathtt{0}$. If $\beta$ lies in no wake of a saddle of depth $\le n$, then $\mathfrak{R}(\beta)=\{1,\dots,n\}$ and $\mathcal{K}(\beta)=\{1,2\}^n$.
\end{enumerate}
\end{thm}

In other words, $\mathcal{K}(\beta)$ is a marker set for $\beta$, and parts (b) and (c) describe it. As for fundamental loops, $\beta$ is traversed in the direction of increasing parameter angle.

\subsection{Proofs}\label{subsec:proofs}

The proof of Theorem~\ref{thm:main} rests on the following description of the first $\star$ in a four-letter itinerary.

\begin{lmm}\label{lem:firstreturn}
Let $\eta\in\Pi_1(s)\setminus\Xi$, and suppose that $I^{\star}_s(\eta)$ begins with $p\star$, where $p$ is a word over $\{0,1,2\}$ of length $n-1$. Then there is a saddle $s'\triangleright s$ such that $p\in\widehat{\mathcal{K}}(s')$, or $p$ begins with a word of $\mathcal{K}(s')$.
\end{lmm}

\begin{proof}
By Lemma~\ref{lem:returnint}, $R_n(\eta)$ lies in $\mathrm{int}\,\Pi_1(s)$ and contains an angle $\theta^*$ with $\sigma^n(\theta^*)=\theta^*$, and $I^{\star}_s(\theta^*)$ also begins with $p\star$. Since $\theta^*$ is periodic and $0\notin\Pi_1(s)$, we have $\theta^*\notin\Xi$. By Lemma~\ref{lem:lobearcs}(b), we have $\theta^*\in A(\Lambda_{s'})$ for some $s'\triangleright s$, of depth $d$, say. By Theorem~\ref{thm:codes}(a), the first $d$ letters of $\theta^*$ in the partition of $s'$ form a word $v\in\mathcal{K}(s')$, and these letters agree with the letters of $I^{\star}_s(\theta^*)$ other than $\star$. If $d\le n-1$, then $p$ begins with $v$, and we are done. Suppose next that $d\ge n$. Then $p=v_0\cdots v_{n-2}$, and $v_{n-1}\ne0$ since $\sigma^{n-1}(\theta^*)$ lies in the $\star$ piece. If $n$ were not a return time of $s'$, we would have $v_{n-1}=k_{n-1}(s')$, so that $k_{n-1}(s')\ne0$. Since $\theta^*\in A(\Lambda_{s'})$ is fixed by $\sigma^n$, Definition~\ref{def:return} would then give $n\in\mathfrak{R}(s')$, a contradiction. Hence $n\in\mathfrak{R}(s')$, and $p\in\widehat{\mathcal{K}}(s')$.
\end{proof}

\begin{proof}[Proof of Theorem~\ref{thm:main}]
We first show that the left-hand side is contained in the right-hand side. Let $\eta\in\Pi_1(s)\setminus\Xi$. By Lemma~\ref{lem:lobearcs}(b), we have $\eta\in A(\Lambda_{s'})$ for some $s'\triangleright s$, of depth $d$ say. If $I^{\star}_s(\eta)$ has no $\star$ among its first $d$ letters, then these are the letters of $\eta$ in the partition of $s'$, which form a word of $\mathcal{K}(s')$ by Theorem~\ref{thm:codes}(a). Otherwise $I^{\star}_s(\eta)$ begins with $p\star$ for a word $p$ over $\{0,1,2\}$, and Lemma~\ref{lem:firstreturn} applies. In both cases $I^{\star}_s(\eta)$ begins with a starred kneading word of a saddle conspicuous to $s$.

Conversely, let $\eta\in\mathbb{T}\setminus\Xi$, and suppose that $I^{\star}_s(\eta)$ begins with a word $w\in K^{\star}(s')$, where $s'\triangleright s$ has depth $d$. If $w\in\mathcal{K}(s')$, then $I^{\star}_s(\eta)$ has no $\star$ among its first $d$ letters, so the first $d$ letters of $\eta$ in the partition of $s'$ form $w$, and hence $\eta\in A(\Lambda_{s'})\subseteq \mathrm{int}\,\Pi_1(s)$ by Theorem~\ref{thm:codes}(a).

Suppose next that $w=p\star$ with $p=v_0\cdots v_{n-2}$, $v\in\mathcal{K}(s')$ and $n\in\mathfrak{R}(s')$. Consider the return interval $R_n(\eta)$ of Lemma~\ref{lem:returnint}, and choose $\xi\in R_n(\eta)$ with $\sigma^n(\xi)=\theta'$, where $\theta'\in A(\Lambda_{s'})\setminus\Xi$. Such a $\xi$ exists, since $\theta'\in\mathrm{int}\,\Pi_1(s)$, and $\xi\notin\Xi$, since $\sigma(\Xi)\subseteq\Xi$. In the partition of $s'$, the first $n-1$ letters of $\xi$ are those of $p$, since there is no $\star$ before position $n-1$, and the letter of $\xi$ at position $n-1$ is $1$ or $2$, since $\sigma^{n-1}(\xi)$ lies in the $\star$ piece. As $n\in\mathfrak{R}(s')$, these first $n$ letters are therefore of the form $v'_0\cdots v'_{n-1}$ for a word $v'\in\mathcal{K}(s')$. The following letters of $\xi$ are those of $\theta'$, whose first $d$ letters form a word $w'\in\mathcal{K}(s')$ by Theorem~\ref{thm:codes}(a). By Theorem~\ref{thm:codes}(b), the first $d$ letters of $v'_0\cdots v'_{n-1}w'$, which are the first $d$ letters of $\xi$, form a word of $\mathcal{K}(s')$. Since $\xi\notin\Xi$, Theorem~\ref{thm:codes}(a) gives $\xi\in A(\Lambda_{s'})\subseteq \mathrm{int}\,\Pi_1(s)$. Thus $R_n(\eta)$ meets $\mathrm{int}\,\Pi_1(s)$, hence $R_n(\eta)\subseteq \mathrm{int}\,\Pi_1(s)$ by Lemma~\ref{lem:returnint}(a), and in particular $\eta\in \mathrm{int}\,\Pi_1(s)$. Thus we are done.
\end{proof}

\begin{proof}[Proof of Theorem~\ref{thm:basic}]
Let $\Lambda$ be the component of $\{H<h_n\}\cap\mathcal{S}_3$ bounded by $\beta$ (Lemma~\ref{lem:basicloop}), so that $A(\beta)=A(\Lambda)$ and $\theta_\beta=\theta_\Lambda$. We prove (b) and (c) first, and then (a).

(b) The loop $\beta$ lies in the wake of a saddle of depth $\le n$ exactly when $\Lambda$ is in the wake case, and then $q=q(\Lambda)$. By Lemma~\ref{lem:basicloop}, $\beta$ has a root if and only if $\Lambda=\Lambda_s$ for a saddle $s$ of depth $n$, that is, by Lemma~\ref{lem:lobe}(a), if and only if $\Lambda$ is in the wake case with $d=n$, and then the root is $q$. In the wake case, $K(\beta)$ consists of the first $n$ letters of $I^+_{\theta^-_q}(\theta^-_q)$. The first $d$ of them form $K(q)$, and since $\sigma^d(\theta^-_q)=0$ lies inside $\mathbb{T}_2(\theta^-_q)$, the others are $\mathtt{2}$. In the exterior case $\theta_\beta=0$, and the angles just above $0$ stay just above $0$, in $\mathbb{T}_1(0)$, so all letters of $K(\beta)$ are $\mathtt{1}$.

(c) The set $A(\beta)$ contains an angle fixed by $\sigma^n$: in the wake case each arc ${[i/3^n,(i+1)/3^n]}$ of $A(\beta)$ (Lemma~\ref{lem:lobe}(c)) contains $i/(3^n-1)$, and in the exterior case $0\in A(\beta)$. So, by Definition~\ref{def:return}, $n\in\mathfrak{R}(\beta)$ if and only if the last letter of $K(\beta)$ is not $\mathtt{0}$. By (b), this letter is $\mathtt{2}$ if $d<n$ and $\mathtt{1}$ in the exterior case, and if $d=n$ it is the last letter of $K(q)$, which is $\mathtt{0}$ or $\mathtt{1}$ by Definition~\ref{def:kneading}. In the exterior case, $0$ is fixed by every $\sigma^m$ and all letters of $K(\beta)$ are $\mathtt{1}$, so every $m\le n$ is a return time, and $\mathcal{K}(\beta)=\{1,2\}^n$.

(a) Let $\lambda_0$, $\mathcal{P}$, $\ell$ and $L$ be as in Section~\ref{subsec:basicloops}, for the component $\Lambda$. By Lemma~\ref{lem:basicloop}, we may go around $\ell$, based at $\lambda_0$, instead of $\beta$, since codes do not change along $R(\theta_\beta+\delta)$. Along $\ell$, the value $H=H(\lambda_0)$ and the pattern $\mathcal{P}$ are constant. For $\lambda\in\ell$, the map $\Phi_\lambda$ maps $\{G>H(\lambda_0)\}$ onto a fixed part of $\mathcal{P}$, and the maps $\Phi_\lambda\circ f\circ\Phi_\lambda^{-1}$ coincide there for all $\lambda\in\ell$, since each agrees with $z\mapsto z^3$ in the B\"ottcher coordinate near infinity. In other words, in the coordinates $\Phi_\lambda$ the dynamics above the level $H(\lambda_0)$ does not move along $\ell$. It maps the top annulus of the piece $P$ of depth $n-1$ containing $v_2$ onto $B_n(\mathcal{P})$, and $\Phi_\lambda(v_2)$ runs once around $L$.

Let us follow a point $z\in J$ with code $x$ at $\lambda_0$ by the holomorphic motion. Since the monodromy commutes with the shift, it suffices to show that the letter $x_0$ changes if and only if $x_0\ne0$ and $f(z)\in P$. The sets $U_0$ and $U_1$ of Section~\ref{subsec:itineraries} move continuously, so the letter $x_0=0$ stays $0$. Suppose next that $x_0\ne0$. Recall that $f$ maps $U_1$ onto $D=\{G<3G_1\}$ as a double cover branched over $v_2$. If $\kappa$ is an arc from $v_2$ to $\partial D$ avoiding $J$, then $f^{-1}(\kappa)$ cuts $U_1$ into two halves, each of which is mapped homeomorphically onto $D\setminus\kappa$. For the arc $\kappa_0$ of the ray through $v_2$ above $v_2$ at $\lambda_0$, these are the halves with the letters $1$ and $2$.

We parametrise $\ell$ by $\tau\in[0,1]$, starting at $\lambda_0$, and let $\kappa_\tau$ be the arc which, in the coordinate $\Phi_{\lambda(\tau)}$, runs from $\Phi_{\lambda(\tau)}(v_2)$ along $L$, against the motion, back to $\Phi_{\lambda_0}(v_2)$, and then up the gradient line of $h_{\mathcal{P}}$ from there. Then $\kappa_0$ is as above. The arcs $\kappa_\tau$ lie above the level $H(\lambda_0)$, away from $J$, and vary continuously for $\tau<1$. Hence the half containing $z(\lambda(\tau))$, with respect to $f^{-1}(\kappa_\tau)$, is labelled by $x_0$ throughout. Near the top the arcs $\kappa_\tau$ and $\kappa_0$ coincide, and in the coordinates $\Phi_\lambda$ nothing moves there. Therefore, for $\tau$ close to $1$, the labels with respect to $\kappa_\tau$ and to $\kappa_0$ agree at points whose image can be joined to the top without crossing the closed curve formed by $\kappa_\tau$ and $\kappa_0$, and they are opposite at points whose image this curve surrounds once. As $\tau\to1$, this curve tends to $\Phi_{\lambda_0}^{-1}(L)$, which lies in the top annulus of $P$, and it surrounds $J\cap P$ once and no other point of $J$. Hence, after one turn, the letter of $z$ is $x_0$ if $f(z)\notin P$, and the other nonzero letter if $f(z)\in P$. Since the pieces move continuously along $\ell$, this does not depend on where $f(z)\in P$ is evaluated.

Finally, by the proof of Theorem~\ref{thm:codes}, applied to $\Lambda$, the points of $J\cap P$ at $\lambda_0$ are exactly those whose codes begin with a word of $\mathcal{K}(\Lambda)=\mathcal{K}(\beta)$. This completes the proof.
\end{proof}

\begin{rmk}\label{rem:noroot}
The basic loop $\beta'_{s_3}$ of Example~(4) in Section~\ref{subsec:monodromy} is $\beta^{(2)}_{s_2}$. Here $K(\beta^{(2)}_{s_2})=\mathtt{02}$ and $2$ is a return time, so its marker set is $\{\mathtt{01},\mathtt{02}\}$. At the next level, $K(\beta^{(3)}_{s_2})=\mathtt{022}$, and $2$ is not a return time: the angles $3/8,5/8$ fixed by $\sigma^2$ do not lie in $A(\beta^{(3)}_{s_2})=[9,10]/27\cup[17,18]/27$. So the marker set of $\beta^{(3)}_{s_2}$ is $\{\mathtt{021},\mathtt{022}\}$, in the notation of~\cite{D} $\mathtt{02}\bar{\mathtt{0}}$. For the basic loop $\beta^{(n)}_\emptyset$ of the exterior component, Theorem~\ref{thm:basic}(c) gives the marker set $\{1,2\}^n$. In the proof of Lemma~\ref{lem:lobe}, the angle along a level curve in this component winds once around the circle. 
\end{rmk}

\subsection{Examples}\label{subsec:examples}

\begin{figure}[t]
\centering
\begin{tikzpicture}[x=0.225cm,y=1cm,font=\footnotesize]
% Pi_1(s) for s={10,17}/27, in units of 1/243, divided by the starred kneading word with which I^*_s begins
% shading: lobe angles of {10,17}/27 (dark), {11,16}/27 (medium), {4,5}/9 (light); hatching: return intervals
\fill[gray!50] (90,0) rectangle (99,0.5) (144,0) rectangle (153,0.5);
\fill[gray!22] (99,0) rectangle (108,0.5) (135,0) rectangle (144,0.5);
\fill[gray!5] (108,0) rectangle (135,0.5);
\foreach \a/\b in {91/98,145/152,102.3333/104.6667,138.3333/140.6667}
  {\fill[pattern=north east lines] (\a,0) rectangle (\b,0.5);}
\draw (90,0) rectangle (153,0.5);
\foreach \x in {91,98,99,102.3333,104.6667,108,135,138.3333,140.6667,144,145,152} {\draw (\x,0) -- (\x,0.5);}
% the starred kneading words
\node[above] at (94.5,0.5) {$\mathtt{0}\star$};
\node[above] at (148.5,0.5) {$\mathtt{0}\star$};
\node[above] at (100.67,0.5) {$\mathtt{011}$};
\node[above] at (106.33,0.5) {$\mathtt{012}$};
\node[above] at (136.67,0.5) {$\mathtt{012}$};
\node[above] at (142.33,0.5) {$\mathtt{011}$};
\node[above] at (121.5,0.5) {$\mathtt{00}$};
\node[above] at (103.5,0.95) {$\mathtt{01}\star$}; \draw[thin] (103.5,0.5) -- (103.5,0.98);
\node[above] at (139.5,0.95) {$\mathtt{01}\star$}; \draw[thin] (139.5,0.5) -- (139.5,0.98);
\node[above] at (89.4,0.95) {$\mathtt{020}$};   \draw[thin] (90.5,0.5) -- (89.8,0.98);
\node[above] at (98.6,0.95) {$\mathtt{010}$};   \draw[thin] (98.5,0.5) -- (98.6,0.98);
\node[above] at (144.4,0.95) {$\mathtt{010}$};  \draw[thin] (144.5,0.5) -- (144.4,0.98);
\node[above] at (153.6,0.95) {$\mathtt{020}$};  \draw[thin] (152.5,0.5) -- (153.2,0.98);
% ticks
\foreach \x/\l in {90/{\frac{10}{27}},99/{\frac{11}{27}},108/{\frac49},135/{\frac59},144/{\frac{16}{27}},153/{\frac{17}{27}}}
  {\draw (\x,0) -- (\x,-0.12); \node[below] at (\x,-0.12) {$\l$};}
% the intervals of the three conspicuous saddles
\foreach \a/\b/\y/\l in {90/153/-1.05/{\{10,17\}/27},99/144/-1.6/{\{11,16\}/27},108/135/-2.15/{\{4,5\}/9}}
  {\draw (\a,\y) -- (\b,\y); \draw (\a,\y-0.08) -- (\a,\y+0.08) (\b,\y-0.08) -- (\b,\y+0.08);
   \node[fill=white,inner sep=1.5pt] at ({(\a+\b)/2},\y) {$\Pi_1(\l)$};}
\end{tikzpicture}
\caption{The interval $\Pi_1(s)$ for $s=\{10,17\}/27$, divided according to the starred kneading word with which $I^\star_s$ begins. The shading shows the lobe angles of the conspicuous saddles $\{10,17\}/27$ (dark), $\{11,16\}/27$ (medium) and $\{4,5\}/9$ (light). The hatched pieces are return intervals: $\sigma^2$ maps each piece $\mathtt{0}\star$, and $\sigma^3$ each piece $\mathtt{01}\star$, onto $\Pi_1(s)$.}\label{fig:wake1027}
\end{figure}
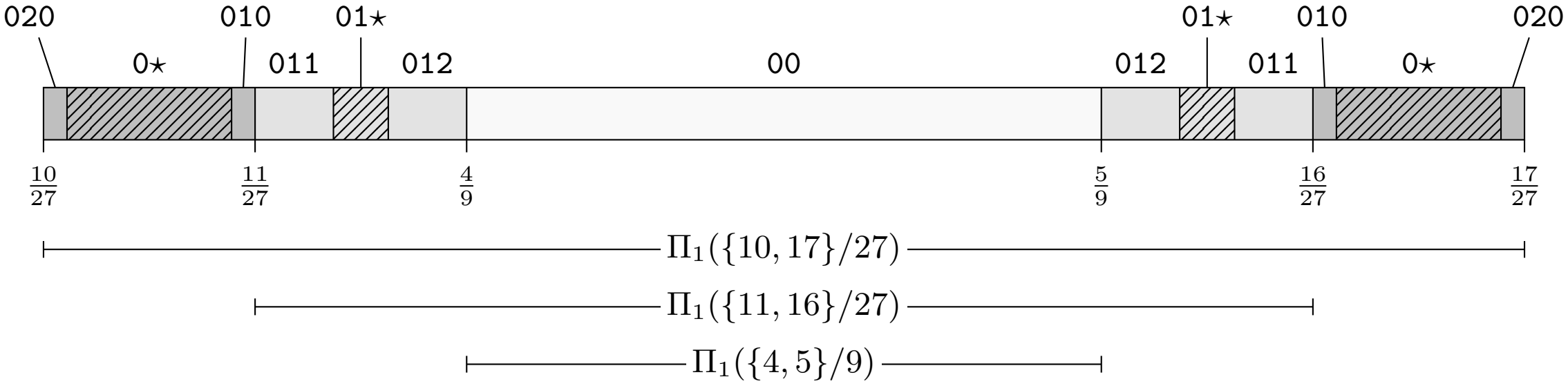

\begin{exm}[$s=\{10,17\}/27$, $K(s)=\mathtt{020}$]\label{ex:depth3}
\[
\begin{array}{lllll}
\hline
s'\triangleright s & K(s') & A(\Lambda_{s'}) & \mathfrak{R}(s') & \text{angles fixed by }\sigma^n\ (n)\\
\hline
\{10,17\}/27 & \mathtt{020} & [10,11],\ [16,17]\ /27 & \{2\} & \tfrac38,\ \tfrac58\ (2)\\[2pt]
\{11,16\}/27 & \mathtt{011} & [11,12],\ [15,16]\ /27 & \{3\} & \tfrac{11}{26},\ \tfrac{15}{26}\ (3)\\[2pt]
\{4,5\}/9 & \mathtt{00} & [4,5]\ /9 & \emptyset & (\tfrac12\text{ lies at a letter }0)\\
\hline
\end{array}
\]
For $\{11,16\}/27$, the time $2$ is not a return time, the only angle of $\Pi_1(\{11,16\}/27)$ fixed by $\sigma^2$ is $\frac12$, which lies in $\Pi_1(\{4,5\}/9)$ rather than in the lobe. The starred kneading words are $K^{\star}(s)=\{\mathtt{010},\mathtt{020},\mathtt{0}\star\}$, $K^{\star}(\{11,16\}/27)=\{\mathtt{011},\mathtt{012},\mathtt{01}\star\}$ and $K^{\star}(\{4,5\}/9)=\{\mathtt{00}\}$. These seven words are exactly the beginnings, up to the first $\star$, of the four-letter itineraries of the angles of $\Pi_1(s)$ (Theorem~\ref{thm:main} and Figure~\ref{fig:wake1027}). By Theorem~\ref{thm:basic}, the basic loops rooted at the three saddles have the marker sets $\{\mathtt{010},\mathtt{020}\}$, $\{\mathtt{011},\mathtt{012}\}$ and $\{\mathtt{00}\}$, written $\mathtt{0}\bar{\mathtt{0}}\mathtt{0}$, $\mathtt{01}\bar{\mathtt{0}}$ and $\mathtt{00}$ in the notation of~\cite{D}.

For $\theta=\frac1{16}$ we have $I_{\theta^-_s}(\theta)=(\mathtt{2101})^\infty$ and $I^{\star}_s(\theta)=(\mathtt{2}\star\mathtt{01})^\infty$. Each star is followed by $\mathtt{012}\in K^{\star}(\{11,16\}/27)$, and exchanging the entries at the stars gives $(\mathtt{2201})^\infty=I_{\theta^+_s}(\theta)$, as in Corollary~\ref{cor:monodromy}.
\end{exm}

\begin{exm}[$s=\{91,152\}/243$, $K(s)=\mathtt{02020}$]\label{ex:depth5}
{\small\setlength{\arraycolsep}{3.5pt}
\[
\begin{array}{lllll}
\hline
s'\triangleright s & K(s') & A(\Lambda_{s'}) & \mathfrak{R}(s') & \text{angles fixed by }\sigma^n\ (n)\\
\hline
\{91,152\}/243 & \mathtt{02020} & [91,92],[97,98],[145,146],[151,152]/243 & \{2,4\} & \tfrac38,\tfrac58\ (2);\ \tfrac25,\tfrac35,\tfrac38,\tfrac58\ (4)\\[2pt]
\{92,97\}/243 & \mathtt{01011} & [92,93],\ [96,97]\ /243 & \{5\} & \tfrac{46}{121},\ \tfrac{48}{121}\ (5)\\[2pt]
\{98,145\}/243 & \mathtt{01021} & [98,99],\ [144,145]\ /243 & \{5\} & \tfrac{49}{121},\ \tfrac{72}{121}\ (5)\\[2pt]
\{146,151\}/243 & \mathtt{01011} & [146,147],\ [150,151]\ /243 & \{5\} & \tfrac{73}{121},\ \tfrac{75}{121}\ (5)\\[2pt]
\{11,16\}/27 & \mathtt{011} & [11,12],\ [15,16]\ /27 & \{3\} & \tfrac{11}{26},\ \tfrac{15}{26}\ (3)\\[2pt]
\{31,32\}/81 & \mathtt{0100} & [31,32]\ /81 & \emptyset & \\[2pt]
\{49,50\}/81 & \mathtt{0100} & [49,50]\ /81 & \emptyset & \\[2pt]
\{4,5\}/9 & \mathtt{00} & [4,5]\ /9 & \emptyset & (\tfrac12\text{: letter }0)\\
\hline
\end{array}
\]
}%
So $\mathcal{K}(s)$ consists of $\mathtt{01010}$, $\mathtt{01020}$, $\mathtt{02010}$ and $\mathtt{02020}$, and the discarded words of $s$ are $\mathtt{0}$, $\mathtt{010}$ and $\mathtt{020}$. Thus $K^{\star}(s)$ consists of $\mathcal{K}(s)$ together with $\mathtt{0}\star$, $\mathtt{010}\star$ and $\mathtt{020}\star$. Note that $\{31,32\}/81$ and $\{49,50\}/81$ have the same kneading sequence. By Theorem~\ref{thm:basic}, the basic loop rooted at $s$ has the four markers $\mathtt{01010}$, $\mathtt{01020}$, $\mathtt{02010}$, $\mathtt{02020}$.

For $\theta=\frac{49}{242}$ we have $I_{\theta^-_s}(\theta)=(\mathtt{10200})^\infty$ and $I^{\star}_s(\theta)=(\star\mathtt{0}\star\mathtt{00})^\infty$. The first star is followed by $\mathtt{0}\star\in K^{\star}(s)$, and the second by $\mathtt{00}\in K^{\star}(\{4,5\}/9)$. In $I_{\theta^-_s}(\theta)$, the entry at position $0$ is followed by $\mathtt{0}*\mathtt{00}$ with $*=\mathtt{2}$, as in Corollary~\ref{cor:monodromy}, and the entry at position $2$ by $\mathtt{00}$. Exchanging the two entries gives $(\mathtt{20100})^\infty=I_{\theta^+_s}(\theta)$.
\end{exm}

\bigskip

\noindent
\textbf{Acknowledgements.}
The authors are grateful to Hiroyuki Inou who helped them to understand the papers~\cite{BH1, BH2}. Numerical experiments performed by his software~\cite{I} were crucial and suggestive at several stages of this project. YI is supported by JSPS KAKENHI Grant Numbers 22H05107 and 23K20218, and TR is supported by 22H05107.

\medskip

\noindent
\textbf{AI disclosure.}
Generative AI tools, including Claude Opus 5.5, were used in the preparation and checking of this manuscript.

\bigskip
{\small\noindent\textsc{Y.I. \& T.R., Department of Mathematics, Kyushu University, Motooka, Fukuoka 819-0395, Japan.}\\
\emph{Emails:} \texttt{yutaka@math.kyushu-u.ac.jp}, \texttt{richards.jordan.thomas.745@m.kyushu-u.ac.jp}\par}


\begin{thebibliography}{BDK}

\bibitem[As]{As} J.~Ashley, \emph{Marker automorphisms of the one-sided $d$-shift.} Ergodic Theory Dynam. Systems \textbf{10} (1990), no.~2, 247--262.

\bibitem[A1]{A1} P.~Atela, \emph{Bifurcations of dynamic rays in complex polynomials of degree two.} Ergodic Theory Dynam. Systems \textbf{12} (1992), no.~3, 401--423.

\bibitem[A2]{A2} P.~Atela, \emph{The Mandelbrot set and $\sigma$-automorphisms of quotients of the shift.} Trans. Amer. Math. Soc. \textbf{335} (1993), no.~2, 683--703.

\bibitem[BB]{BB} H.~Baik, J.~Baik, \emph{Monodromy through narrow bifurcation locus of the Mandelbrot set.} Glas. Mat. Ser.~III \textbf{61} (2026), no.~1, 77--115.

\bibitem[BDK]{BDK} P.~Blanchard, R.~L.~Devaney, L.~Keen, \emph{The dynamics of complex polynomials and automorphisms of the shift.} Invent. Math. \textbf{104} (1991), no.~3, 545--580.

\bibitem[B]{B} B.~Branner, \emph{Puzzles and para-puzzles of quadratic and cubic polynomials.} Complex dynamical systems (Cincinnati, OH, 1994), 31--69, Proc. Sympos. Appl. Math., 49, AMS Short Course Lecture Notes, Amer. Math. Soc., Providence, RI, 1994.

\bibitem[BH1]{BH1} B.~Branner, J.~Hubbard, \emph{The iteration of cubic polynomials. I. The global topology of parameter space.} Acta Math. \textbf{160} (1988), no.~3-4, 143--206.

\bibitem[BH2]{BH2} B.~Branner, J.~Hubbard, \emph{The iteration of cubic polynomials. II. Patterns and parapatterns.} Acta Math. \textbf{169} (1992), no.~3-4, 229--325.

\bibitem[C]{C} D.~Calegari, \emph{Big mapping class groups and complex dynamics.} Course notes (2019).

\bibitem[D]{D} L.~DeMarco, \emph{Combinatorics and topology of the shift locus.} Conformal dynamics and hyperbolic geometry, 35--48, Contemp. Math., 573, Amer. Math. Soc., Providence, RI, 2012.

\bibitem[DP]{DP} L.~DeMarco, K.~Pilgrim, \emph{The classification of polynomial basins of infinity.} Annales Scientifiques de l'\'Ecole Normale Sup\'erieure \textbf{50} (2017), no.~4, 799--877.

\bibitem[I]{I} H.~Inou,
\textit{QFract.}
A Qt-based fractal viewer.

\bibitem[IR1]{IR1} Y.~Ishii, T.~Richards, \emph{Pseudo-monodromy and the Mandelbrot set.} Trans. Amer. Math. Soc. \textbf{379} (2026), no.~3, 2093--2110.

\bibitem[IR2]{IR2} Y.~Ishii, T.~Richards, Work in progress (2026).

%\bibitem[LS]{LS} E.~Lau, D.~Schleicher, \emph{Internal addresses in the Mandelbrot set and irreducibility of polynomials.} Preprint available at arXiv:math/9411238

\bibitem[Li]{Li} C.~Lipa, \emph{Monodromy and H\'enon mappings.} PhD thesis, Cornell University (2009).

\bibitem[M]{M} J.~Milnor, \emph{Remarks on iterated cubic maps.} Experiment. Math. \textbf{1} (1992), no.~1, 5--24.

\bibitem[MSS]{MSS} R.~Ma\~n\'e, P.~Sad, D.~Sullivan, \emph{On the dynamics of rational maps.} Ann. Sci. \'Ecole Norm. Sup. (4) \textbf{16} (1983), no.~2, 193--217.

\bibitem[R]{R} T.~Richards, \emph{On monodromy and complex H\'enon maps.} PhD thesis, University of Warwick (2022).

\end{thebibliography}
\end{document}